\documentclass[11pt]{amsart}
\usepackage{ben}

\title[Navier-Stokes $L^2(\bT^2)$]{On uniqueness and non-uniqueness of weak solutions to the 2D Navier-Stokes equations with finite energy}

\author{Hedong Hou}
\address{Department of Mathematics, R\"amistrasse 101, ETH Z\"urich, 8092 Z\"urich, Switzerland}
\email{hedong.hou@math.ethz.ch}

\date{December 21, 2026}
\keywords{Navier-Stokes equations, non-uniqueness, weak solutions, Ladyzhenskaya-Prodi-Serrin criterion, Brownian motion, bilinear operators}
\subjclass{35Q30, 
76D05, 
35A02, 
60J65, 
42B37, 
42B20. 
}

\begin{document}

\begin{abstract}
We establish the non-uniqueness of weak solutions to the Navier-Stokes equations in $C([0,T];L^2(\bT^2))$, by introducing a new mechanism called the ``skipping-stone mechanism''. We also prove the uniqueness of stationary weak solutions in $L^2(\bT^2)$.
\end{abstract}

\maketitle

\section{Introduction}
\label{sec:intro}
Consider the incompressible Navier-Stokes equations
\begin{equation}
    \tag{NS}
    \label{e:NS}
    \begin{cases}
    \partial_t u - \Delta u + \Div(u \otimes u) + \nabla p = 0 \\
    \Div u = 0 \\
    u(0) = u_0, \quad \Div u_0 = 0
    \end{cases}
\end{equation}
on the $d$-dimensional torus $\bT^d:=\bR^d/\bZ^d$ for $d \ge 2$. Let $T>0$ and $u_0 \in L^2(\bT^d)$ be divergence free. We say that $u \in L^2((0,T) \times \bT^d)$ is a \emph{weak solution} to \eqref{e:NS} with initial data $u_0$ if $u(t)$ is weakly divergence free for a.e. $t \in (0,T)$, and for any divergence-free test function $\phi \in C_c^\infty([0,T) \times \bT^d)$,
\[ \int_{\bT^d} u_0 \cdot \phi(0) + \int_0^T \int_{\bT^d} u \cdot \partial_t \phi + \int_0^T \int_{\bT^d} u \cdot \Delta \phi + \int_0^T \int_{\bT^d} (u \otimes  u) : \nabla \phi = 0. \]

Leray \cite{Leray1934} and Hopf \cite{Hopf1951} proved that for any divergence-free initial data $u_0 \in L^2(\bT^d)$, there exists a global weak solution
\[ \ovu \in C_\ssfw([0,T];L^2) \cap L^2((0,T);H^1), \quad T>0 \]
to \eqref{e:NS} with initial data $u_0$, which also satisfies the energy inequality
\[ \frac{1}{2} \|\ovu(t)\|_2^2 + \int_{t_0}^t \|\nabla \ovu(s)\|_2^2 ds \le \frac{1}{2} \|\ovu(t_0)\|_2^2 \]
for any $t>t_0$ and a.e. $t_0 \ge 0$, including $t_0=0$. Here, $C_\ssfw([0,\infty);L^2)$ denotes the space of weakly continuous functions from $[0,\infty)$ to $L^2(\bT^d)$. 

By Galiean transformation, here and in the sequel, we may assume that $u_0$ is of mean zero, and so is $u(t)$ for any $t>0$. We thus infer from Poincar\'e's inequality that they satisfy the energy bound
\begin{equation}
    \label{e:energy-bd-LH}
    \|\ovu(t)\|_2^2 \le e^{-8 \pi^2 t} \|u_0\|_2^2, \quad t \ge 0.
\end{equation}

Observe that the Navier-Stokes equations (posed on $\bR^d$) enjoy the scaling
\[ u(t,x) \mapsto \lambda u(\lambda^2 t,\lambda x), \]
and the Lebesgue spaces $L^d$ are scale-invariant (or called \emph{critical}). The reader can refer to the work of Kato \cite{Kato1984-NS} for local well-posedness in $L^d$, as well as \cite{Fujita-Kato1964-NS,Kato-Ponce1994,Cannone1997-Besov,Planchon1998-Besov,Koch-Tataru2001-BMO-1} in other critical spaces. 

In particular, in the 2D case, the energy space $L^2$ becomes critical. In this energy critical case, Ladyzhenskaya \cite{Ladyzhenskaya1959-NS-2D} established weak-strong uniqueness and global regularity of Leray-Hopf weak solutions. Namely, for any $u_0 \in L^2(\bT^2)$, the Leray-Hopf weak solution $\ovu$ is smooth on $(0,\infty) \times \bT^2$ and unique in the space $C_\ssfw([0,T];L^2(\bT^2)) \cap L^2((0,T);H^1(\bT^2))$. 

More generally, Prodi \cite{Prodi1959-LPS}, Serrin \cite{Serrin1962-LPS} and Ladyzhenskaya \cite{Ladyzhenskaya1967-LPS} established a criterion for weak-strong uniqueness and global regularity of \emph{Leray-Hopf} weak solutions for all $d \ge 2$. It asserts that for any initial data $u_0 \in L^2(\bT^d)$, there exists at most one Leray-Hopf weak solution $\ovu$ in the (sub-)critical solution class
\begin{equation}
    \label{e:LPS}
    \ovu \in L^p((0,T);L^q(\bT^d)), \quad 2 \le p \le \infty, ~ d \le q \le \infty, ~ \frac{2}{p}+\frac{d}{q} \le 1, 
\end{equation}
and moreover, $\ovu$ is smooth on $(0,T] \times \bT^d$. The reader can also refer to the work of Kozono and Sohr \cite{Kozono-Sohr1996-LH-unique-LinftyL3}, and Escauriaza, Seregin and {\v S}ver\'ak \cite{Eskauriaza-Seregin-Sverak2003-LPS-LinftyL3} for the proof of the endpoint case.

This criterion was further extended by Fabes, Jones and Rivi\`ere \cite{Fabes-Jones-Riviere1972-Lp} to \emph{arbitrary} weak solutions. They proved that \emph{any} weak solution
\[ u \in L^p((0,T);L^q(\bT^d)), \quad 2<p<\infty, ~ d<q<\infty, ~ \frac{2}{p}+\frac{d}{q} \le 1 \]
is automatically a Leray-Hopf weak solution. Hence, $u$ is regular and unique in this class. In the endpoint case, Furioli, Lemari\'e-Rieusset and Terraneo \cite{Furioli-Lemarie-Rieusset-Terraneo2000-C0L3} proved uniqueness of weak solutions in the solution class
\[ u \in C([0,T];L^d(\bT^d)), \quad d \ge 3. \]
See also the works of Meyer \cite{Meyer1997-NS-HA} and Monniaux \cite{Monniaux1999-C0L3} for different proofs. Lions and Masmoudi \cite{Lions-Masmoudi2001-C0L3} further relaxed it to $L^\infty([0,T];L^d(\bT^d))$ for $d \ge 4$. In the 2D case, Lemarié-Rieusset \cite{Lemarie-Rieusset2025-sing-sol} proved uniqueness in the Lorentz space $C^0_t L^{2,1}_x$. However, for $d=2$, the uniqueness of weak solutions in $C([0,T];L^2(\bT^2))$ remains widely open.

In this paper, we solve this problem. We prove that the uniqueness of weak solutions \emph{fails} in $C([0,T];L^2(\bT^2))$, by constructing a weak solution $u \in C([0,T];L^2(\bT^2))$ that violates the energy bound \eqref{e:energy-bd-LH}, and hence differs from the Leray-Hopf weak solutions.

\begin{theorem}[Non-uniqueness of weak solutions]
    \label{thm:nonunique}
    Let $T>0$ and $\epsilon>0$. There exists a divergence-free initial data $u_0 \in L^2(\bT^2)$ of mean zero with
    \begin{equation}
        \label{e:u0-small}
        \|u_0\|_2 < \epsilon,
    \end{equation}
    which admits a weak solution $u \in C([0,T];L^2(\bT^2))$ to the Navier-Stokes equations \eqref{e:NS} so that
    \begin{equation}
        \label{e:u-energy-gap}
        \|u(T)\|_2^2 > e^{-8 \pi^2 T} \|u_0\|_2^2.
    \end{equation}
    Consequently, $u$ is \emph{not} a Leray-Hopf weak solution.
\end{theorem}

Combining Theorem \ref{thm:nonunique} with the other endpoint $L^2_t L^\infty_x$ treated in the work of Cheskidov and Luo \cite{Cheskidov-Luo2022-LpLinfty}, we present the following sharp Ladyzhenskaya-Prodi-Serrin criterion for general weak solutions.
\begin{theorem}[Ladyzhenskaya-Prodi-Serrin criterion for weak solutions]
    Let $u_0 \in L^2(\bT^d)$ be divergence free and $u \in L^2((0,T) \times \bT^d)$ be a weak solution to the Navier-Stokes equations \eqref{e:NS} with initial data $u_0$. Suppose that
    \[ u \in L^p((0,T);L^q(\bT^d)), \quad 2 \le p < \infty, ~ d<q \le \infty, ~ \frac{2}{p}+\frac{d}{q} \le 1. \]
    Then $u$ is a Leray-Hopf weak solution. Consequently, $u$ is regular on $(0,T) \times \bT^d$ and unique in $L^p_t L^q_x$. For $p=\infty$, the statements also hold for 
    \[ \begin{cases}
    u \in L^\infty([0,T];L^d(\bT^d))  & \text{ if } d \ge 4 \\
    u \in C([0,T];L^d(\bT^d))  & \text{ if } d=3
    \end{cases}, \]
    but fail for $d=2$.
\end{theorem}

Let us briefly review some recent non-uniqueness results for the Navier-Stokes equations in both energy spaces and critical spaces. Buckmaster and Vicol \cite{Buckmaster-Vicol2019-C0L2,Buckmaster-Vicol2019-ems-survey} first established non-uniqueness of weak solutions in the (\emph{supercritical}) energy space $C^0_t L^2_x(\bT^3)$, using the convex integration approach introduced by De Lellis and Sz\'ekelyhidi \cite{DeLellis-Szekelyhidi2013-convex-int}. Buckmaster, Colombo and Vicol \cite{Buckmaster-Colombo-Vicol2022} later extended it to $C^0_t L^2_x \cap C^0_t W^{1,1}_x(\bT^3)$. Two works of Cheskidov and Luo \cite{Cheskidov-Luo2022-LpLinfty,Cheskidov-Luo2023-C0Lp} proved non-uniqueness in the supercritical spaces $L^p_t L^\infty_x(\bT^d)$ for $d \ge 2$ and $1 \le p < 2$, and in $C^0_t L^q_x(\bT^2)$ for $1 \le q<2$, respectively. 

Meanwhile, Albritton, Bru\`e and Colombo \cite{Albritton-Brue-Colombo2022-NS-nonunique} obtained non-uniqueness of Leray-Hopf weak solutions to the 3D \emph{forced} Navier-Stokes equations. They employed the approach proposed by Jia and \v Sver\'ak \cite{Jia-Sverak2015-NS-nonunique} and the unstable vortices constructed by Vishik \cite{Vishik2018_nonunique-Euler-I,vishik2018_nonunique-Euler-II}. Mengual and Solera \cite{Mengual-Solera2026-2D-NS-SQG-forced-nonunique} extended it to the 2D case, proving non-uniqueness in $L^\infty_t L^2_x(\bR^2)$ for the forced equations.

In critical spaces, Coiculescu and Palasek \cite{Coiculescu-Palasek2025-nonunique-BMO-1} introduced an odd-even cancellation mechanism to prove non-uniqueness for certain initial data in the endpoint critical space $\bmo^{-1}(\bT^3)$. A recent work of Cheskidov, Dai and Palasek \cite{Cheskidov-Dai-Palasek2025-NS} further extended it to any $d \ge 2$ and any \emph{smooth} initial data, by establishing an inverse energy cascade mechanism. Their constructed non-unique solutions belong to $L^\infty_t \bmo^{-1}_x$ and exhibit the instantaneous type I blow up. However, it forces the energy also blows up, i.e., $\|u(t)\|_2 \to \infty$ as $t \to 0$.

One may also consider to construct non-zero \emph{stationary} weak solutions in $L^2(\bT^d)$, which indeed violate the energy bound \eqref{e:energy-bd-LH} as the energy does not decay, and hence differ from the Leray-Hopf weak solutions. For $d \ge 4$, Luo \cite{Luo2019-NS-stationary} constructed such solutions in $L^2(\bT^d)$, also using convex integration. A very recent work of Zhao \cite{Zhao2026-NS-3D-stationary-L2} extended it to $d=3$. For $d=2$, Lemari\'e-Rieusset \cite{Lemarie-Rieusset2025-sing-sol} constructed non-zero stationary \emph{singular} solutions in $H^{-1} \cap \bmo^{-1}(\bT^2)$. Ashkarian, Bhargava, Gismondi and Novack \cite{Ashkarian-Bhargava-Gismondi-Novack2025} extended it to the supercritical Lebesgue spaces $L^p(\bT^2)$ for all $1 \le p<2$. Fujii \cite{Fujii2026-nonuniqueness-NS} discussed the existence of non-zero stationary singular solutions in certain \emph{critical} Besov spaces $B^s_{p,q}(\bT^d)$ for $d \ge 3$. Cheskidov and the author \cite{Cheskidov-Hou2026-NS-nonunique-Besov} constructed such solutions in \emph{all} the negative Besov spaces $B^s_{p,q}(\bT^d)$ for any $s<0$, $p,q \in [1,\infty]$, and $d\ge2$, particularly including the \emph{subcritical} ones. We also proved that such solutions cannot exist in $L^2 \cap B^{-1}_{\infty,1}(\bT^d)$ for any $d \ge 2$. However, the uniqueness of stationary weak solutions in $L^2(\bT^2)$ remains open.

Our next theorem solves this problem. We prove the uniqueness of stationary weak solutions in $L^2(\bT^2)$. Together with Theorem \ref{thm:nonunique}, we provide a complete picture of uniqueness (or called \emph{rigidity}) and non-uniqueness (or called \emph{flexibility}) of weak solutions to the 2D Navier-Stokes equations with finite energy.

\begin{theorem}[Uniqueness of stationary weak solutions]
    \label{thm:stationary}
    Let $u \in L^2(\bT^2)$ be a stationary weak solution to the Navier-Stokes equations \eqref{e:NS} of mean zero. Then $u=0$.
\end{theorem}

\subsection{Difficulty of the proofs}
Let us briefly explain the difficulties for proving these two theorems. 

\subsubsection{Uniqueness}
\label{sssec:difficulty-unique}
First, to prove uniqueness, the classical energy estimates fails. Indeed, consider the difference $w:=u-\ovu$ between an arbitrary weak solution $u \in C^0_t L^2_x$ and the Leray-Hopf weak solution $\ovu$ with the same initial data. Then formally, the energy estimate of $w$, i.e., testing the equation of $w$ against $w$ itself, yields that
\[ \frac{1}{2} \frac{d}{dt} \|w\|_2^2 + \|\nabla w\|_2^2 = -\int_{\bT^2} (w\cdot\nabla)\ovu\cdot w \le\frac{1}{2} \|\nabla w\|_2^2 + C\|\nabla\ovu\|_2^2 \|w\|_2^2. \]
However, the condition $u \in C^0_t L^2_x$ alone does not suffice to ensure $w \in L^2_t H^1_x$, so the trilinear term may not make sense. 

The arguments in critical spaces using the notion of mild solutions also fail. Recall that we say $u$ is a \emph{mild solution} to \eqref{e:NS} with initial data $u_0$ if it satisfies the integral equation
\[ u(t) = e^{t\Delta} u_0 - B(u,u)(t) \]
in the sense of distributions $\scrD'((0,T) \times \bT^d)$, where the bilinear operator $B$ is given by
\begin{equation}
    \label{e:B}
    B(u,v)(t) := \int_0^t e^{(t-s)\Delta} \bP \Div(u \otimes v)(s) ds.
\end{equation}
Here $\bP$ denotes the Leray projection onto divergence-free vector fields. The Fourier multiplier of $\bP$ is given by
\[ \bP_k := \bI - \frac{1}{|k|^2} k \otimes k, \quad k \in \bZ^d \setminus \{0\}. \]
The smoothing effect of the Oseen kernel yields that
\[ \|e^{(t-s)\Delta} \bP\Div (u \otimes v)\|_{L^d} \lesssim (t-s)^{-1} \|u\|_{L^d} \|v\|_{L^d}. \]
The time singularity $(t-s)^{-1}$ is non-integrable, and thus prevents a direct contraction argument. In fact, Oru \cite[Th\'eor\`eme III-3.1]{Oru1998-these} showed that $B$ is not bounded in $C^0_tL^3_x(\bR^3)$. Thus, to prove uniqueness in $C^0_t L^d_x$ for $d \ge 3$, we need estimates in some auxiliary space. For instance, Furioli, Lemari\'e-Rieusset and Terraneo \cite{Furioli-Lemarie-Rieusset-Terraneo2000-C0L3} use the Besov space $\DotB^{1/2}_{2,\infty}(\bR^3)$, Meyer \cite{Meyer1997-NS-HA} uses the Lorentz space $L^{3,\infty}(\bR^3)$, and Monniaux \cite{Monniaux1999-C0L3} uses the maximal regularity estimates of the heat semigroup in $L^p_t L^d_x(\bR^d)$ for $2<p<\infty$. Instead, Lions and Masmoudi \cite{Lions-Masmoudi2001-C0L3} develop a dual formulation to reduce the problem of uniqueness to that of existence of weak solutions to a dual problem. 

However, all of these arguments do not extend to the 2D case. Indeed, we first extend Oru's result to the 2D case.
\begin{prop}
    \label{prop:B-unbdd-C0L2}
    The bilinear operator $B$ is not bounded from $C([0,T];L^2(\bT^2)) \times C([0,T];L^2(\bT^2))$ to $C([0,T];L^2(\bT^2))$.
\end{prop}
Moreover, the estimates in the Besov space $\DotB^0_{2,\infty}(\bT^2)$ as in \cite{Furioli-Lemarie-Rieusset-Terraneo2000-C0L3} and in the Lorenz space $L^{2,\infty}(\bT^2)$ as in \cite{Meyer1997-NS-HA} do not ensure $u \otimes u \in L^1(\bT^2)$. The maximal regularity argument in \cite{Monniaux1999-C0L3} is based on the boundedness of the operator $(-\Delta)^{-1} \bP \Div$ from $L^{d/2}$ to $L^d$, which holds for $d \ge 3$ due to Hardy-Littlewood-Sobolev inequality, but fails for $d=2$. Finally, the duality argument in \cite{Lions-Masmoudi2001-C0L3} requires the estimate $\nabla \phi \in L^q_t L^{\frac{d}{d-2}}_x$ for the weak solution $\phi$ to the dual problem to treat the drift $u \cdot \nabla \phi$. For $d \ge 3$, it can be deduced from the fact that $\phi \in L^q_t W^{2,\frac{d}{d-1}}_x$ (also from maximal regularity estimates of the heat semigroup), using the Sobolev embedding $W^{1,\frac{d}{d-1}}(\bT^d) \hookrightarrow L^{\frac{d}{d-2}}(\bT^d)$. But for $d=2$, it fails since $W^{1,2}(\bT^2) \simeq H^1(\bT^2)$ does not necessarily embed into $L^\infty(\bT^2)$.

To prove Theorem \ref{thm:stationary}, we further exploit the smallness of the high frequency tail of $u$. Indeed, we show that any stationary weak solution $u \in L^2(\bT^2)$ in fact also belongs to $B^{-1}_{\infty,1}(\bT^2)$. Thus, we directly invoke \cite[Theorem 1.10]{Cheskidov-Hou2026-NS-nonunique-Besov} to get $u=0$. To prove $u \in B^{-1}_{\infty,1}$, we employ a complex representation of the trace-free tensor product $u \ringotimes u$, enlightened by the work of Choffrut and Sz\'ekelyhidi \cite{Choffrut-Szekelyhidi2014}. To treat the high-frequency error, we use a bilinear integral operator and introduce a novel bilinear estimate. We present this bilinear estimate here since we believe that it might be of independent interest for its own.
\begin{prop}[Bilinear estimates]
    \label{prop:stationary-bilinear}
    Let $K(y,z)$ be smooth on $\{(y,z) \in \bT^d \times \bT^d : y \ne z\}$ with the pointwise kernel bound
    \[ |\partial_y^\alpha \partial_z^\beta K(y,z)| \le |y-z|^{-|\alpha|-|\beta|}, \quad |\alpha|,|\beta| \le 2d. \]
    Then for any $f,g\in L^1(\bT^d)$,
    \begin{equation}
        \label{e:stationary-bilinear}
        \left| \iint_{\bT^d \times \bT^d} f(y) K(y,z) g(z) dy dz \right| \lesssim \|f\|_{B^{-d}_{\infty,\infty}} \|g\|_1 + \|f\|_1 \|g\|_{B^{-d}_{\infty,\infty}}.
    \end{equation}
\end{prop}

\begin{remark}
    \label{rem:bilinear-Rd-comparison}
    Proposition \ref{prop:stationary-bilinear} is also valid in the whole space $\bR^d$ with the homogeneous norm $\DotB^{-d}_{\infty,\infty}(\bR^d)$. This refines the classical estimates by Maz'ya and Shaposhnikova \cite[Theorem 2.1]{Mazya-Shaposhnikova2009-MazyaPhi}, see also \cite{Stolyarov2024-MazyaPhi}. Indeed, for any trace-free complex coefficient matrix $A$ and $v \in \Cc(\bR^d)$, take $K(y,z) = \frac{1}{|y-z|^2} (y-z)^T A(y-z)$, $f=(-\Delta)^{\frac{d+2}{4}} v$, and $g=\ovf$. As $L^1(\bR^d) \hookrightarrow \DotB^{-d}_{\infty,\infty}(\bR^d)$, we obtain
    \[ \left| \int_{\bR^d} (A\nabla v) \cdot \overline{\nabla v} \right| \lesssim \|(-\Delta)^{\frac{d+2}{4}} v\|_{L^1} \|(-\Delta)^{\frac{d+2}{4}} v\|_{\DotB^{-d}_{\infty,\infty}} \lesssim \|(-\Delta)^{\frac{d+2}{4}} v\|_{L^1}^2. \]
\end{remark}

\subsubsection{Non-uniqueness}
\label{sssec:difficulty-nonunique}
On the other hand, to prove non-uniqueness, we also need to introduce new mechanisms. The convex integration approach works for $d \ge 3$ but may not extend to the 2D case. Indeed, in this approach, the solution is constructed by iteratively adding a perturbation $w$ to the approximate solution $v$ at each step. More precisely, we express the error of an approximate solution $v$ to \eqref{e:NS} by a symmetric trace-free matrix $R$, called the \emph{Reynolds stress}. Then $v$ satisfies the Navier-Stokes-Reynolds equations
\begin{equation*}
    \tag{NSR}
    \label{e:NSR}
    \begin{cases}
        \partial_t v - \Delta v + \Div(v \otimes v) + \nabla p = \Div R \\
        \Div v=0 \\
        v(0)=u_0, \quad \Div u_0 = 0,
    \end{cases}
\end{equation*}
and hence, the perturbation $w$ satisfies the equation
\[ \Div(w \otimes w + R) - \Delta w + \partial_t w + \Div(v \otimes w + w \otimes v) + \nabla p = \Div \ovR, \]
where $\ovR$ denotes the remaining error of the new approximate solution $\ovv := v+w$. In the case of $L^2(\bT^2)$, to make the error $w \otimes w+R$ small, we need to impose $\|w\|_2 \sim \|R\|_1^{1/2}$. However, as $W^{1,1}(\bT^2) \hookrightarrow L^2(\bT^2)$, it implies that
\[ \|\nabla w\|_1 \gtrsim \|w\|_2 \sim \|R\|_1^{1/2}, \]
so the remaining error $\ovR$ may not be small. 

Therefore, to prove the non-uniqueness asserted in Theorem \ref{thm:nonunique}, we introduce a new mechanism, called the ``skipping-stone mechanism''. The main idea of this mechanism is to construct approximate solutions $v$ from solutions to the linear Stokes equation driven by a \emph{random point stress}, whose center moves along a \emph{Brownian motion}. Then we show that with positive probability, the energy of $v$ exceeds the Leray-Hopf energy bound \eqref{e:energy-bd-LH}, and the error stress is small enough so that it can be corrected by adding a corrector $w$ via the fixed-point argument.

\subsection{Notations}
\label{ssec:notation}
Write $X \lesssim Y$ if $X \le CY$ with an irrelevant constant $C$, $X \lesssim_A Y$ if the constant depends on $A$, and $X \sim Y$ if $X \lesssim Y$ and $Y \lesssim X$.

Denote by $\bI$ the identity matrix, by $\id$ the identity operator, and by $\bfe_1,\ldots,\bfe_d$ the standard basis of $\bR^d$. For vectors $u,v \in \bR^d$, the tensor product $u \otimes v$ and the trace-free tensor product $u \ringotimes v$ are defined by
\[ (u \otimes v)_{i,j} = u_i v_j, \quad u \ringotimes v := u \otimes v - \frac{1}{d} (u \cdot v) \bI. \]
For matrices $A,B \in \mat_d(\bR)$, write $A:B = \sum_{i,j} A_{ij} B_{ij}$. Write
\[ (\nabla v)_{ij} = \partial_j v_i, \quad (\Div A)_i = \sum_j \partial_j A_{ij}. \]

The pair $\langle \cdot,\cdot \rangle$ denotes the dual pairing between distributions and test functions on the prescribed set, which is clear from the context.

\subsection{Organization}
\label{ssec:organization}
Section \ref{sec:mechanism} presents the skipping-stone mechanism and the road-map of the proof of Theorem \ref{thm:nonunique}. Sections \ref{sec:approx}, \ref{sec:B-est}, and \ref{sec:refined-approx} furnish the proof with details. The proof of Proposition \ref{prop:B-unbdd-C0L2} is also presented in Section \ref{sec:B-est}. Section \ref{sec:stationary} is devoted to the proofs of Theorem \ref{thm:stationary} and Proposition \ref{prop:stationary-bilinear}.

\subsection{Acknowledgments}
The author was supported by the Simons Initiative for the Geometry of Flows. The author first encountered the problem in a talk by Pierre-Gilles Lemarié-Rieusset at the conference ``Mathematics of fluids in motion: Recent results and trends'' held at CIRM in Marseille in November 2024. The main mechanism was developed on Barceloneta Beach during the ``Advanced Course on Free Boundary Problems'' held at CRM in Barcelona in October 2026.

The author would also like to thank Alexey Cheskidov for an enlightening discussion and Jean-François Le Gall for his influence on the author's understanding of the probability theory. The paper was completed during a visit to Westlake University. The author thanks the conference organizers, CIRM, CRM, and Westlake University for their hospitality.

\subsection{AI statement}
The author developed the main mechanism and conducted the detailed computations. During the preparation of this manuscript, ChatGPT 6.1 Sol assisted with reviewing standard probability results, especially in Section \ref{ssec:pf-lemma-iteration}, and identifying literature relevant to Remark \ref{rem:bilinear-Rd-comparison}. The author verified all the computations and references and takes full responsibility.
\section{The skipping-stone mechanism}
\label{sec:mechanism}
Let us briefly explain the idea of the mechanism by heuristic computations. To get an approximate solution $v$ to \eqref{e:NS}, we need to balance the linear diffusion term $\Delta v$ and non-linear self-interaction term as
\begin{equation}
    \label{e:Deltav~Pdiv(v*v)}
    \Delta v \approx \bP\Div(v \otimes v), \quad \text{ i.e., } \quad v \approx \Delta^{-1} \bP\Div(v \otimes v).
\end{equation}
We remark that \textit{a posteriori}, an exact balance is excluded by Theorem \ref{thm:stationary}, which indeed shows the uniqueness of stationary weak solutions in $L^2(\bT^2)$. But as aforementioned, we may allow a small error that can be removed by adding a corrector via the fixed-point argument for the evolutionary equations. This exactly distinguishes the flexibility of the evolutionary equations from the rigidity of the stationary solutions.

Denote by $\hatv$ or $\cF(v)$ the Fourier transform of $v$, given by
\[ \hatv(k) = \cF(v)(k) := \int_{\bT^2} v(x) e^{-2\pi i k\cdot x} dx, \quad k \in \bZ^2. \]
Then the balance condition \eqref{e:Deltav~Pdiv(v*v)} implies the power decay
\begin{equation}
    \label{e:|v(k)|~|k|^-1}
    |\hatv(k)| \sim |k|^{-1},
\end{equation}
which coincides with the criticality of $L^2(\bT^2)$. In particular, it suggests that $\hatv$ has a tail at all the frequency scales, or equivalently, $v$ should contain arbitrarily small wavelength. So it excludes lacunary (e.g., double exponential) Fourier coefficients, and concentration of building blocks (for intermittency) as in the convex integration schemes.

\subsection{Point stress}
\label{ssec:pt-stress}
A key observation is that a Dirac mass $\delta_X$ concentrated at a single point $X \in \bT^2$ is of zero wavelength and contains all the frequency scales as desired. Meanwhile, observe that the operator $\Delta^{-1} \bP \Div$ in the balance condition \eqref{e:Deltav~Pdiv(v*v)} has the Fourier multiplier of order $|k|^{-1}$. Therefore, to get the power decay $|\hatv(k)| \sim |k|^{-1}$ as in \eqref{e:|v(k)|~|k|^-1}, we may consider the ansatz given by the solution to the linear Stokes equation driven by a point stress. To this end, we pick the simplest non-trivial symmetric trace-free matrix
\[ D := \begin{pmatrix}
1 & 0 \\
0 & -1
\end{pmatrix}, \]
and the point stress is given by $-\delta_X D$. So the ansatz should satisfy
\begin{equation}
    \label{e:Deltav~Pdiv(delta_XD)}
    \Delta v \approx \bP\Div(\delta_X D), \quad \text{ i.e. } \quad v \approx \Delta^{-1} \bP \Div(\delta_X D).
\end{equation}
To make the error small, we need to impose that the self-interaction $v\otimes v$ approximates the point stress $\delta_X D$ as
\begin{equation}
    \label{e:Pdiv(v*v)~Pdiv(delta_XD)}
    \bP \Div(v \otimes v) \approx \bP\Div(\delta_X D).
\end{equation}
Combining these two conditions yields the balance condition \eqref{e:Deltav~Pdiv(v*v)}.

One may consider the na\"ive ansatz $V_X$ as the solution to the linear stationary Stokes equation driven by the point stress $-\delta_X D$ with a fixed center $X \in \bT^2$, i.e.,
\[ V_X := \Delta^{-1} \bP \Div(\delta_X D). \]
However, it does not work, due to the symmetry of the point stress $\delta_X D$ with respect to swapping the coordinates $\iota:(x_1,x_2) \mapsto (x_2,x_1)$. Indeed, by translation, assume that $X=0$ and note that $\iota \circ (\delta_0 D) \circ \iota = -\delta_0 D$. Hence, we have $\iota \circ V_0 \circ \iota = -V_0$, but $\iota \circ (V_0 \otimes V_0) \circ \iota = V_0 \otimes V_0$, a contradiction to \eqref{e:Pdiv(v*v)~Pdiv(delta_XD)}.

To break this strong symmetry, we need to consider a moving center $X:\bR \to \bT^2$ along one direction, which brings the anisotropy. Without loss of generality, we assume that $X$ moves along the direction $\bfe_1$. Our first ansatz $V$ is given by the solution to the linear evolutionary Stokes equation
\begin{equation}
    \label{e:V-eq}
    \begin{cases}
        \partial_t V - \Delta V + \nabla p = -\Div(\delta_{X(t)} D) \\
        \Div V = 0.
    \end{cases}
\end{equation}
In this case, we need to adapt the condition \eqref{e:Deltav~Pdiv(delta_XD)} as
\begin{equation}
    \label{e:DeltaV~Pdivdelta_X(t)D}
    \Delta V \approx \bP\Div(\delta_{X(t)} D), \text{ i.e., } V \approx \Delta^{-1} \bP\Div(\delta_{X(t)} D) \approx V_{X(t)}, \quad t>0,
\end{equation}
to get the decay rate $|\hatV(k)| \sim |k|^{-1}$ as in \eqref{e:|v(k)|~|k|^-1}. To this end, we take Duhamel's formula starting from $t=-\infty$ instead of $t=0$. Namely, consider the ansatz
\[ V(t) := -\int_{-\infty}^t e^{(t-s)\Delta} \bP \Div(\delta_{X(s)} D) ds. \]
Indeed, for any $k \in \bZ^2 \setminus \{0\}$, using change of variable $r=t-s$, we have
\begin{equation}
    \label{e:V-V_X}
    \begin{aligned}
        \hatV(t,k)-\hatV_{X(t)}(k)
        &= -2\pi i\bP_k Dk \int_{-\infty}^t e^{-4\pi^2|k|^2(t-s)} \left(e^{-2\pi i k\cdot X(s)} - e^{-2\pi i k\cdot X(t)} \right) ds \\
        &= \hatV_{X(t)}(k) \int_0^\infty 4\pi^2 |k|^2 r e^{-4\pi^2|k|^2 r} \left( e^{2\pi ik \cdot (X(t)-X(t-r))} -1 \right) \frac{dr}{r}.
    \end{aligned}
\end{equation}
If $|X(t)-X(t-r)| = o(r^{1/2})$ as $r \to 0$, then we get
\[ \left| e^{2\pi ik \cdot (X(t)-X(t-r))} - 1 \right| \lesssim |k| |X(t)-X(t-r)| = |k| o(r^{1/2}). \]
As $|\hatV_{X(t)}(k)| \sim |k|^{-1}$, we infer that $|\hatV(t,k)-\hatV_{X(t)}(k)| = o(|k|^{-1})$ as $|k| \to \infty$. Hence, such motion does not perturb the leading coefficients of $V_{X(t)}$, and the leading term of $V$ still preserves the strong symmetry with respect to swapping the coordinates.

Thus, to break the symmetry, we need to impose that
\begin{equation}
    \label{e:X(t)-X(t-r)}
    |X(t)-X(t-r)| \sim r^{1/2}.
\end{equation}
Indeed, notice that the integral in \eqref{e:V-V_X} concentrates at the time scale $r \sim |k|^{-2}$, so the condition \eqref{e:X(t)-X(t-r)} suggests the correct order as
\begin{equation}
    \label{e:phase-X(t)-X(t-r)}
    \left| e^{2\pi ik \cdot (X(t)-X(t-r))} - 1 \right| \sim |k| r^{1/2} \sim 1,
\end{equation}
and hence,
\begin{equation}
    \label{e:V-VX(t)}
    |\hatV(t,k)-\hatV_{X(t)}(k)| \sim |\hatV_{X(t)}(k)| \sim |k|^{-1}.
\end{equation}
This preserves the decay rate \eqref{e:|v(k)|~|k|^-1}, while also providing strong enough perturbation to break the symmetry.

Moreover, to make the approximation \eqref{e:DeltaV~Pdivdelta_X(t)D} hold for any $t>0$, we also impose that $|X(t)-X(t-r)|$ is independent of $t$ but depends only on $r$. However, it cannot hold simultaneously with the constraint \eqref{e:X(t)-X(t-r)} for any deterministic path $X$.

Therefore, we consider the Brownian motion, which attains all of these properties in the sense of expectations.

\subsection{Brownian motion}
\label{ssec:brownian-motion}
Let $(\Omega,\scrB,\bfP)$ be a probability space. Let $(B_t)_{t \in \bR}$ be a two-sided Brownian motion. The reader can refer to \cite{LeGall2016} for the precise definition and properties of the Brownian motions. Let $X_0 \in \bT^2$ be a uniform starting point that is independent of $B$. Define
\[ X(t) := X_0 + \sqrt{2} B_t \bfe_1 \quad \text{ on } \bT^2. \]
As discussed before, we take the ansatz $V$ as the solution to the linear Stokes equation \eqref{e:V-eq} driven by this $X(t)$, that is,
\[ V(t):=-\int_{-\infty}^t e^{(t-s)\Delta} \bP\Div(\delta_{X(s)} D) ds. \]
The above properties thus directly follow from the fundamental properties of Brownian motions. Indeed, the joint law of $(B_t-B_{t-r})_{r \ge 0}$ is independent of $t$, and so is $\bE|X(t)-X(t-r)|$. The properties \eqref{e:X(t)-X(t-r)} and \eqref{e:phase-X(t)-X(t-r)} follow from direct computations as
\[ \bE |X(t)-X(t-r)|^2 = 2\bE |B_t-B_{t-r}|^2 = 2r, \]
and
\begin{align*}
    \bE\left| e^{2\pi ik \cdot (X(t)-X(t-r))} - 1 \right|^2 
    &= \bE\left( 2-2\cos(2\pi k\cdot(X(t)-X(t-r))) \right) \\
    &= 2-2e^{-4\pi^2 k_1^2 r} \sim 1,
\end{align*}
when $r \sim |k|^{-2} \sim k_1^{-2}$. To show \eqref{e:V-VX(t)}, we consider the moving frame via translation by $X(t)$ so that the center is normalized to the origin. Write
\begin{equation}
    \label{e:W}
    W(t,x) := V(t,x+X(t)),
\end{equation}
and the Fourier coefficients of $W$ are given by
\begin{equation}
    \label{e:hatW(t,k)}
    \begin{aligned}
        \hatW(t,k)
        &= e^{2\pi i k\cdot X(t)} \hatV(t,k) \\
        &=-2\pi i \bP_k Dk \int_0^\infty e^{-4\pi^2 |k|^2 r + 2\pi i \sqrt{2} k_1 (B_t-B_{t-r})} dr.
    \end{aligned}
\end{equation}
Note that
\begin{equation}
    \label{e:|W(t,k)|<|k|^-1}
    |\hatW(t,k)| \lesssim |k|^{-1},
\end{equation}
which agrees with the decay rate \eqref{e:|v(k)|~|k|^-1}. Moreover, as $V_{X(t)}(x+X(t)) = V_0(x)$, using the identity $\bE e^{2 \pi i \sqrt{2} k_1\left(B_t-B_{t-r}\right)}=e^{-4 \pi^2 k_1^2 r}$, we take the expectation in \eqref{e:V-V_X} after translation to get that
\[ \bE\hatW(t,k) - \hatV_0(k) = -\frac{k_1^2}{|k|^2+k_1^2} \hatV_0(k). \]
Note that $|\hatV_0(k)|$ is of order $|k|^{-1}$, and so is $|\bE\hatW(t,k) - \hatV_0(k)|$, which agrees with the decay rate in \eqref{e:V-VX(t)}.

The above heuristic computations suggest that the ansatz $V$ satisfies the essential orders to preserve the decay rate in \eqref{e:|v(k)|~|k|^-1} and break the symmetry in \eqref{e:Pdiv(v*v)~Pdiv(delta_XD)}. To show that the approximation \eqref{e:Pdiv(v*v)~Pdiv(delta_XD)} really works, we need to study the self-interactions of $V$. Fix $k \in \bZ^2 \setminus \{0\}$. Using the moving frame, we get the formal expansion
\[ \widehat{V \ringotimes V}(k) = \sum_{l \in \bZ^2 \setminus \{0\}} \hatV(t,k-l) \ringotimes \hatV(t,l) = e^{-2\pi ik \cdot X(t)} \sum_{l \in \bZ^2 \setminus \{0\}} \hatW(t,l) \ringotimes \hatW(t,k-l). \]

To treat the series, we employ the paraproduct theory, see \cite{Coifman-Meyer1978,Bony1981-paraproduct}. Namely, we split it into two parts, the main term on high frequency $|l| \ge 2|k|$ and the low frequency error $|l| < 2|k|$. 

As $|\hatW(t,l)| \lesssim |l|^{-1}$, we infer that the low frequency part is bounded. 

For high frequency $|l| \ge 2|k|$, we diagonalize the interaction by approximating the term $\hatW(t,k-l)$ by $\hatW(t,-l)$. Direct computation shows that
\begin{equation}
    \label{e:E(W*W(l))}
    \bE(\hatW(t,l) \otimes \hatW(t,-l)) = \frac{1}{4 \pi^2 |l|^2 (|l|^2 + l_1^2)} \bP_l Dl \otimes \bP_l Dl.
\end{equation} 
Thus, we define
\begin{equation}
    \label{e:Lambda(l)}
    \Lambda(l) := \bE(\hatW(t,l) \ringotimes \hatW(t,-l)) = \frac{1}{4\pi^2 |l|^2 (|l|^2+l_1^2)} \bP_l Dl \ringotimes \bP_l Dl,
\end{equation}
and extend it as a function on $\bR^2 \setminus \{0\}$, given by
\[ \Lambda(\xi) := \frac{1}{4\pi^2 |\xi|^2 (|\xi|^2+\xi_1^2)} \bP_\xi D\xi \ringotimes \bP_\xi D\xi, \quad \xi \in \bR^2 \setminus \{0\}, \]
where $\bP_\xi := \bI-\frac{1}{|\xi|^2} \xi \otimes \xi$. We approximate the summation on lattice points $\sum_{l \in \bZ^2 \setminus \{0\}} \Lambda(l)$ via the integration of its extension $\Lambda(\xi)$ on $\{\xi \in \bR^2:|\xi| \ge 1\}$.

\begin{prop}[Error estimates of $W$]
    \label{prop:W*W}
    Let $k \in \bZ^2 \setminus \{0\}$.
    \begin{enumerate}[label=\normalfont(\roman*)]
        \item \label{item:W*W-diagonalized-error}
        For any $l \in \bZ^2 \setminus \{0\}$ with $|l| \ge 2|k|$, the diagonalized error holds
        \[ \left| \bE(\hatW(t,l) \ringotimes \hatW(t,k-l)) - \Lambda(l) \right| \lesssim |k||l|^{-3}. \]

        \item \label{item:Lambda-S1-int}
        There is a constant $c_*>0$ such that
        \[ \int_{\bS^1} \Lambda(\xi) d\sigma(\xi) = c_*D, \]
        where $d\sigma$ denotes the arc-length measure of $\bS^1$.
    \end{enumerate}

    Consequently, for any $N \ge 2|k|$, the estimates hold that
    \begin{equation}
        \label{e:EW*W~N}
        \left| \sum_{N \le |l| < 2N} \bE(\hatW(t,l) \ringotimes \hatW(t,k-l)) - c_*D \log 2 \right| \lesssim |k| N^{-1}.
    \end{equation}
\end{prop}
The proof of Proposition \ref{prop:W*W} is deferred to Section \ref{sec:approx}.

Therefore, the approximation \eqref{e:Pdiv(v*v)~Pdiv(delta_XD)} holds in the sense that in the moving frames, for any Fourier coefficients $k \in \bZ^2 \setminus \{0\}$, we have
\begin{align*}
    \sum_{N \le |l| < 2N} 2\pi i \bP_k \bE(\hatW(t,l) \ringotimes \hatW(t,k-l)) k = c_* \log 2 \cF(\bP\Div(\delta_0 D))(k) + O\left( \frac{|k|^2}{N} \right).
\end{align*}

\subsection{Approximate solutions}
\label{ssec:v}
Notice that the decay rate \eqref{e:|v(k)|~|k|^-1} alone does not ensure $V \in L^2(\bT^2)$. To get an approximate solution $v \in L^2(\bT^2)$, we need to put a weight $a$ on the Fourier coefficients of $V$, which decays slower than any power rate so that the decay rate \eqref{e:|v(k)|~|k|^-1} is not interfered. Namely, consider the ansatz
\begin{equation}
    \label{e:v}
    \begin{aligned}
        \hatv(t,k) 
        &:= a(|k|) \hatV(t,k) \\
        &= -2\pi i a(|k|) e^{-2\pi i k\cdot X(t)} \bP_k Dk \int_0^\infty e^{-4\pi^2 |k|^2 r + 2\pi i \sqrt{2} k_1 (B_t-B_{t-r})} dr.
    \end{aligned}
\end{equation}
Here, we may pick the weight $a$ independent of $t$ since $\hatV(t,k)$ already approximates a stationary solution. Define the Reynolds stress $R$ by
\[ \hatR(t,k) := \widehat{v \ringotimes v}(t,k) - a(|k|) D e^{-2\pi ik \cdot X(t)}, \quad k \in \bZ^2 \setminus \{0\}. \]
Then $v$ satisfies the Navier-Stokes-Reynolds equations
\begin{equation}
    \label{e:v-NSR}
    \partial_t v - \Delta v + \bP\Div(v \otimes v) = \bP\Div R.
\end{equation}

To make the Reynolds stress $R$ small, we first infer from Proposition \ref{prop:W*W} that the self-interaction of $v \ringotimes v$ can be approximated as
\begin{align*}
    \bE\left( e^{2\pi i k\cdot X(t)} \widehat{v \ringotimes v}(t,k) \right)
    &= \sum_{l \in \bZ^2 \setminus \{0,k\}} a(|l|) a(|k-l|) \bE( \hatW(t,l) \ringotimes \hatW(t,k-l) ) \\
    &\approx \int_{|\xi|\ge |k|} a(|\xi|)^2 \Lambda(\xi) d\xi = c_*D \int_{|k|}^\infty a(r)^2\frac{dr}{r},
\end{align*}
which should approximate $a(|k|)D$. To this end, we impose that
\begin{equation}
    \label{e:a-relation}
    a(\rho) = c_* \int_\rho^\infty a(r)^2 \frac{dr}{r}, \quad \rho \ge 1.
\end{equation}
Taking derivatives on both sides yields $\rho a'(\rho)=-c_*a(\rho)^2$. The solution to this ODE is given by
\begin{equation}
    \label{e:a}
    a(\rho) := \frac{1}{c_*(\lambda + \log\rho)}, \quad \rho \ge 1, \quad \lambda \ge 1.
\end{equation}
In particular, this weight \eqref{e:a} also implies that $v \in L^2$. Indeed, note that $a(r) \sim a(\rho)$ when $r \sim \rho$, so Parseval's identity yields that
\[ \|v(t)\|_{L^2}^2 \lesssim \sum_{k \ne 0} \frac{a(|k|)^2}{|k|^2} \lesssim \sum_{N \text{ dyadic}} a(N)^2 \lesssim a(1)^2+\int_1^\infty a(r)^2\frac{dr}{r} \lesssim \lambda^{-1}. \]

We summarize the properties of the approximate solutions in the following
\begin{prop}[Properties of the approximate solution $v$]
    \label{prop:v}
    Let $\lambda \ge 2$. Let $t \in \bR$ and $k \in \bZ^2 \setminus \{0\}$.
    \begin{enumerate}[label=\normalfont(\roman*)]
        \item \label{item:v-C0L2} 
        For almost surely $\omega \in \Omega$, the function $t \mapsto v(t,\omega)$ is continuous from $\bR$ to $L^2(\bT^2)$. Moreover, the bound holds that
        \[ \sup_{\omega \in \Omega} \|v(t,\omega)\|_2^2 \lesssim \lambda^{-1}. \]

        \item \label{item:v-energy-E}
        The energy is preserved in the sense of expectation, i.e.,
        \[ \bE\|v(t)\|_2^2 = \bE\|v(0)\|_2^2 \sim \lambda^{-1}. \]

        \item \label{item:v*v(k)-a(k)D-error}
        The estimate of the approximation error holds that
        \[ \left| \bE\left( e^{2\pi ik \cdot X(t)} \widehat{v \ringotimes v}(t,k) \right) - a(|k|)D \right| \lesssim (\lambda + \log |k|)^{-2}. \]
    \end{enumerate}
\end{prop}

The proof of Proposition \ref{prop:v} is also deferred to Section \ref{sec:approx}.

\subsection{Refined approximate solutions}
\label{ssec:tilv}
To obtain an exact solution $u$ to \eqref{e:NS}, we construct a corrector $w$ for the prescribed approximate solution $v$ via fixed-point argument. However, Proposition \ref{prop:B-unbdd-C0L2} yields that the bilinear operator $B$ is \emph{not} bounded on $C^0_t L^2_x$. Thus, enlightened by the ideas in \cite{Furioli-Lemarie-Rieusset-Terraneo2000-C0L3,Meyer1997-NS-HA}, we introduce an auxiliary space $\scrH^s$ to control the bilinear operator $B$.
\begin{definition}[$\scrH^s$ space]
    \label{def:H^s}
    Let $T>0$ and $\lambda \ge 1$. Let $s \ge 0$. The space $\scrH^s$ consists of measurable functions $f$ on $[0,T] \times \bT^2$ so that $\hatf(t,0)=0$ for any $t \in [0,T]$, the function $t \mapsto \hatf(t,k)$ is continuous on $[0,T]$ for any $k \in \bZ^2 \setminus \{0\}$, and
    \[ \|f\|_{\scrH^s} := \sup_{0 \le t \le T} \sup_{k \ne 0} |k|(\lambda + \log|k|)^s |\hatf(t,k)| < \infty. \]
\end{definition}
This space resembles $L^\infty_t B^1_{\infty,\infty}$ but with an extra power of the logarithm weight, which captures the weight $a$ in the Fourier coefficients of $v$.

\begin{prop}[Estimates in $\scrH^s$]
    \label{prop:H^s}
    Let $s \ge 1$ and $\lambda \ge 2$.
    \begin{enumerate}[label=\normalfont(\roman*)]
        \item \label{item:H^s-embed-C0L2}
        The space $\scrH^s$ embeds into $C([0,T];L^2)$ with the bound
        \[ \|f\|_{C^0_t L^2_x} \lesssim \lambda^{1/2-s} \|f\|_{\scrH^s}. \]

        \item \label{item:H^s-B-est}
        Suppose $\lambda \ge 2s$. Then for any $f \in \scrH^1$ and $g,h \in \scrH^s$, the bilinear estimates hold that
        \begin{align}
            \label{e:B-est-H^1*H^s}
            \|B(f,g)\|_{\scrH^s} &\lesssim s^{-1} \|f\|_{\scrH^1} \|g\|_{\scrH^s}, \\
            \label{e:B-est-H^s}
            \|B(g,h)\|_{\scrH^s} &\lesssim s^{-1} \lambda^{1-s} \|g\|_{\scrH^s} \|h\|_{\scrH^s}.
        \end{align}
    \end{enumerate}
\end{prop}

We prove Proposition \ref{prop:H^s} in Section \ref{ssec:pf-H^s}. 

Now, we construct the corrector $w$. To make $u:=v+w$ a solution to \eqref{e:NS}, we infer from the equation of $v$, \eqref{e:v-NSR}, that $w$ should satisfy the equation
\[ \begin{cases}
    \partial_t w - \Delta w + \bP\Div(w \otimes w + v \otimes w + w \otimes v) = -\bP\Div R \\
    w(0)=0
\end{cases}. \]
We construct the solution $w$ by the fixed-point argument. To treat the external force, we infer from the Duhamel formula of $v$ given by \eqref{e:v-NSR} that
\begin{align*}
    -\int_0^t e^{(t-s)\Delta}\bP\Div R(s) ds
    &= e^{t\Delta}v(0)-v(t)-B(v,v)(t) \\
    &= e^{t\Delta}\bigl(v+\tilB(v,v)\bigr)(0)-\bigl(v+\tilB(v,v)\bigr)(t),
\end{align*}
where the extended bilinear operator $\tilB$ is defined by
\[ \tilB(u,v)(t) := \int_{-\infty}^t e^{(t-s)\Delta} \bP\Div (u \otimes v)(s) ds. \]
Write
\[ \Phi(v) := v + \tilB(v,v). \]
To run the fixed-point argument in $\scrH^s$, we need $\Phi(v)$ to be small in $\scrH^s$.

However, we cannot directly verify this smallness condition for $v$ itself. Instead, we construct a refined approximate solution $\tilv$ with this extra smallness so that
\begin{equation}
    \label{e:w-eq}
    w(t) = - B(w,w)(t) - B(\tilv,w)(t) - B(w,\tilv)(t) + e^{t\Delta} \Phi(\tilv)(0) - \Phi(\tilv)(t).
\end{equation}
Meanwhile, we also need $\tilv$ close to $v$ in $C^0_t L^2_x$ to preserve the energy gap. We quantify these errors by a random variable $\Psi$. For $\alpha \ge 0$, define
\[ \Psi := \frac{\lambda}{\log^\alpha(\lambda+2)} \left( \lambda^{1/2} \|\tilv-v\|_{C^0_t L^2_x} + \|\tilv-v\|_{\scrH^1} + \|\Phi(\tilv)\|_{\scrH^s} \right). \]

\begin{prop}[Properties of the refined approximate solution $\tilv$]
    \label{prop:tilv}
    Let $s \ge 2$ and $\lambda \ge 2$. Then there exist an exponent $\alpha \ge 0$ (depending only on $s$) and a refined approximate solution $\tilv$ so that the following properties hold.
    \begin{enumerate}[label=\normalfont(\roman*)]
        \item \label{item:tilv-C0L2}
        For almost surely $\omega \in \Omega$, the function $t \mapsto \tilv(t,\omega)$ is continuous from $\bR$ to $L^2(\bT^2)$.
        
        \item \label{item:tilv-EPsi}
        The uniform error bound holds that
        \[ \sup_{\lambda \ge 2} \bE\Psi < \infty. \]
    \end{enumerate}
\end{prop}

The refined approximate solution $\tilv$ is constructed via iteration. Define $v_1 := v$ and $v_{n+1} := v_n + w_{n+1}$, where $w_{n+1}$ denotes the perturbation. Then we have
\begin{equation}
    \label{e:Phi(vn+1)}
    \begin{aligned}
        \Phi(v_{n+1})
        &= \Phi(v_n) + \tilB(v, w_{n+1}) + \tilB(w_{n+1}, v) + w_{n+1} \\
        &\quad + \tilB(v_n-v, w_{n+1}) + \tilB(w_{n+1}, v_n-v) + \tilB(w_{n+1},w_{n+1}).
    \end{aligned}
\end{equation}
The convex integration approach for the Navier-Stokes equations treats the previous error $\Phi(v_n)$ via the non-linear term $\tilB(w_{n+1}, w_{n+1})$ and leave the transport error $\tilB(v, w_{n+1})$ and the Nash error $\tilB(w_{n+1}, v)$ as the remaining error for the next perturbation, see e.g., \cite{Buckmaster-Vicol2019-C0L2,Buckmaster-Vicol2019-ems-survey}. 

In contrast, here, we design the perturbation $w_{n+1}$ itself to treat the previous error, transport error, and the Nash error. Indeed, notice that for any $k \in \bZ^2 \setminus \{0\}$, by extracting the diagonalized error and the low frequency error, we get
\begin{equation}
    \label{e:transport-Nash-approx}
    \begin{aligned}
        &\cF \left( \tilB(v,w_{n+1}) + \tilB(w_{n+1},v) \right)(t,k) \\
        &\quad = 2\pi i \bP_k \int_{-\infty}^t e^{-4\pi^2 |k|^2 (t-s)} \cF \left( v \ringotimes w_{n+1} + w_{n+1} \ringotimes v \right)(s,k) k ds \\
        &\quad \approx 4\pi i \bP_k \int_{-\infty}^t e^{-4\pi^2 |k|^2 (t-s) - 2\pi i k \cdot X(s)} \left( \sum_{|l| \ge 4|k|} \bE(\hatv(s,l) \ringotimes \hatw_{n+1}(s,-l)) \right) k ds 
    \end{aligned}
\end{equation}
To preserve the symmetry with respect to swapping coordinates for the approximate solutions, we impose that
\[ w_{n+1}(t,Dx) = D w_{n+1}(t,x). \]
Thus, by change of variable $l \mapsto Dl$, we know that the sum $\sum_{|l| \ge 4|k|} \bE(\hatv(s,l) \ringotimes \hatw_{n+1}(s,-l))$ is invariant under the conjugate of $D$, i.e.,
\begin{align*}
    D \left( \sum_{|l| \ge 4|k|} \bE(\hatv(s,l) \ringotimes \hatw_{n+1}(s,-l)) \right) D
    &= \sum_{|l| \ge 4|k|} \bE(\hatv(s,Dl) \ringotimes \hatw_{n+1}(s,-Dl)) \\
    &= \sum_{|l| \ge 4|k|} \bE(\hatv(s,l) \ringotimes \hatw_{n+1}(s,-l)).
\end{align*}
Moreover, since it is also trace-free, we infer that 
\begin{equation}
    \label{e:bn-discrete}
    \sum_{|l| \ge 4|k|} \bE(\hatv(s,l) \ringotimes \hatw_{n+1}(s,-l)) \approx -\frac{1}{2} b_n(|k|) D
\end{equation}
for some coefficient $b_n(|k|)$ depending only on $|k|$. Gathering these computations and the formula of $V$ (cf. \eqref{e:W}) implies that
\[ \cF \left(\tilB(v, w_{n+1}) + \tilB(w_{n+1}, v) \right)(t,k) \approx b_n(|k|) \hatV(t,k). \]

Therefore, we consider the ansatz
\begin{equation}
    \label{e:wn+1}
    w_{n+1} := -\Phi(v_n) - V_n,
\end{equation}
where
\begin{equation}
    \label{e:Vn}
    \hatV_n(t,k) := b_n(|k|) \hatV(t,k) \quad k \in \bZ^2 \setminus \{0\}.
\end{equation}

The detailed proof of Proposition \ref{prop:tilv} is presented in Section \ref{sec:refined-approx}.

\subsection{Proof of Theorem \ref{thm:nonunique}}
\label{ssec:pf-thm-nonunique}
Admitting Propositions \ref{prop:W*W}, \ref{prop:v}, \ref{prop:H^s}, and \ref{prop:tilv}, let us prove Theorem \ref{thm:nonunique}.

\begin{proof}[Proof of Theorem \ref{thm:nonunique}]
    Let $T>0$ and $\epsilon>0$. Define the energy gap $G$ with respect to the Leray-Hopf energy bound \eqref{e:energy-bd-LH} by
    \[ G := \|v(T)\|_2^2-e^{-8\pi^2 T}\|v(0)\|_2^2. \]
    Proposition \ref{prop:v} \ref{item:v-C0L2} yields that
    \begin{equation}
        \label{e:supG(omega)}
        \sup_{\omega \in \Omega} G(\omega) \le C\lambda^{-1},
    \end{equation}
    where $C>0$ denotes the implicit constant in \ref{item:v-C0L2}, and \ref{item:v-energy-E} yields that
    \[ \bE G = (1-e^{-8\pi^2 T})\bE\|v(0)\|_2^2 \sim \lambda^{-1}. \]
    Let $\delta>0$ be a sufficiently small parameter so that $4\delta \lambda^{-1} \le \bE G$ for all $\lambda \ge 2$. Then using \eqref{e:supG(omega)}, we split the expectation $\bE G$ at $2\delta \lambda^{-1}$ to get
    \[ 4\delta \lambda^{-1} \le \bE G \le 2\delta \lambda^{-1} + C \lambda^{-1} \bfP(G \ge 2\delta \lambda^{-1}). \]
    In particular, we have
    \[ \bfP(G \ge 2\delta \lambda^{-1}) \ge 2\delta/C > 0. \]

    Let $s \ge 2$ and $\lambda \ge 2s$ to be determined. Take $\alpha \ge 0$ and the refined approximate solution $\tilv$ given by Proposition \ref{prop:tilv}. In particular, \ref{item:tilv-EPsi} yields that $\sup_{\lambda \ge 2} \bE \Psi < \infty$, so we may pick sufficiently large $C_0>0$ so that
    \[ \sup_{\lambda \ge 2}\bE\Psi/C_0 \le \delta/C. \]
    Markov's inequality thus yields that
    \[ \bfP(G \ge 2\delta \lambda^{-1}, \Psi \le C_0) \ge \bfP(G \ge 2\delta \lambda^{-1}) - \bE \Psi/C_0 \ge \delta/C >0. \]

    From now on, we fix an event $\omega \in \Omega$ such that the functions $t \mapsto v(t,\omega)$ and $t \mapsto \tilv(t,\omega)$ are both continuous from $\bR$ to $L^2(\bT^2)$, ensured by Propositions \ref{prop:v} \ref{item:v-C0L2} and \ref{prop:tilv} \ref{item:tilv-C0L2}, and
    \[ G(\omega) \ge 2\delta \lambda^{-1}, \quad \Psi(\omega) \le C_0. \]
    With slight abuse of notation, in the sequel, we write $v=v(\omega)$ and $\tilv=\tilv(\omega)$ for this particular choice of $\omega$.
    
    Let us construct the corrector $w$ for this deterministic $\tilv$. Recall that $w$ satisfies the integral equation \eqref{e:w-eq} as
    \[ w(t) = - B(w,w)(t) - \left( B(\tilv,w)(t) + B(w,\tilv)(t) \right) + \left( e^{t\Delta} \Phi(\tilv)(0) - \Phi(\tilv)(t) \right). \]
    
    First, for the bilinear term, Proposition \ref{prop:H^s} \ref{item:H^s-B-est} yields that
    \begin{equation}
        \label{e:contraction-est-B(w,w)}
        \|B(w,w)\|_{\scrH^s} \lesssim s^{-1} \lambda^{1-s} \|w\|_{\scrH^s}^2.
    \end{equation}

    Next, for the linear term $B(\tilv,w)+B(w,\tilv)$, as $\Psi \le C_0$, we have
    \begin{equation}
        \label{e:error-Phi}
        \lambda^{1/2}\|\tilv-v\|_{C^0_t L^2_x}+\|\tilv-v\|_{\scrH^1}+\|\Phi(\tilv)\|_{\scrH^s} \lesssim \lambda^{-1} \log^\alpha(\lambda+2).
    \end{equation}
    Meanwhile, we get from the definition of $v$ \eqref{e:v} and the weight $a$ \eqref{e:a} that
    \[ \|v\|_{\scrH^1} \lesssim 1, \]
    where the implicit constant is independent of $\lambda$ and $\omega$. Thus, combining Proposition \ref{prop:H^s} \ref{item:H^s-B-est} and \eqref{e:error-Phi} implies that
    \begin{equation}
        \label{e:contraction-est-B(v,w)-B(w,v)}
        \begin{aligned}
            \|B(\tilv,w)+B(w,\tilv)\|_{\scrH^s} 
            &\lesssim s^{-1} \|\tilv\|_{\scrH^1} \|w\|_{\scrH^s} \\
            &\lesssim s^{-1} (\|v\|_{\scrH^1} + \|\tilv-v\|_{\scrH^1}) \|w\|_{\scrH^s} \\
            &\lesssim s^{-1} (1+\lambda^{-1} \log^\alpha(\lambda+2)) \|w\|_{\scrH^s}.
        \end{aligned}
    \end{equation}
    
    For the external force $e^{t\Delta} \Phi(\tilv)(0) - \Phi(\tilv)$, we infer from the classical heat semigroup estimates with the bound \eqref{e:error-Phi} that
    \begin{equation}
        \label{e:contraction-est-force}
        \| e^{t\Delta} \Phi(\tilv)(0) - \Phi(\tilv)(t) \|_{\scrH^s} \lesssim \|\Phi(\tilv)\|_{\scrH^s} \lesssim \lambda^{-1} \log^\alpha(\lambda+2).
    \end{equation}
    
    Now, pick $s \ge 2$ and $\lambda \ge 2s$ sufficiently large so that
    \[ s^{-1} \ll 1, \quad \lambda^{-1} \log^\alpha(\lambda+2) \ll 1. \]
    Thus, the Banach fixed-point theorem applies to the integral equation \eqref{e:w-eq}, ensured by the estimates in \eqref{e:contraction-est-B(w,w)}, \eqref{e:contraction-est-B(v,w)-B(w,v)}, and \eqref{e:contraction-est-force}, with the estimate
    \[ \|w\|_{\scrH^s} \lesssim \| e^{t\Delta} \Phi(\tilv)(0) - \Phi(\tilv)(t) \|_{\scrH^s} \lesssim \lambda^{-1} \log^\alpha(\lambda+2). \]
    Using the embedding in Proposition \ref{prop:H^s} \ref{item:H^s-embed-C0L2}, we further get 
    \[ \|w\|_{C^0_t L^2_x} \lesssim \lambda^{1/2-s}\|w\|_{\scrH^s} \lesssim \lambda^{-s-1/2} \log^\alpha(\lambda+2). \]

    Therefore, by construction, $u=\tilv+w$ is a mild (hence weak) solution to \eqref{e:NS} with initial data $u(0)=\tilv(0)$. Let us finish by verifying smallness of the initial data \eqref{e:u0-small} and the energy gap \eqref{e:u-energy-gap} for $u$. To this end, we compare $u$ and $v$. Notice that Proposition \ref{prop:v} \ref{item:v-C0L2} yields that
    \[ \|v\|_{C^0_t L^2_x} \lesssim \lambda^{-1/2}, \]
    and \eqref{e:error-Phi} yields that
    \[ \|u-v\|_{C^0_t L^2_x} \le \|w\|_{C^0_t L^2_x} + \|\tilv-v\|_{C^0_t L^2_x} \lesssim \lambda^{-3/2} \log^\alpha(\lambda+2). \]
    Then we obtain
    \begin{align*}
        \sup_{0 \le t \le T} \left| \|u(t)\|_2^2-\|v(t)\|_2^2 \right|
        &\le \|u-v\|_{C^0_t L^2_x} \left(2\|v\|_{C^0_t L^2_x}+\|u-v\|_{C^0_t L^2_x}\right) \\
        &\lesssim \lambda^{-2}\log^\alpha (\lambda+2).
    \end{align*}
    We also infer that
    \[ \|u(0)\|_2 \le \|v(0)\|_2+\|(u-v)(0)\|_{L^2_x} \le \|v\|_{C^0_t L^2_x} + \|u-v\|_{C^0_t L^2_x} \lesssim \lambda^{-1/2}. \]
    Pick sufficiently large $\lambda$ such that
    \[ \lambda^{-2} \log^\alpha(\lambda+2) \ll \delta \lambda^{-1}, \quad \lambda^{-1/2} \ll \epsilon. \]
    The smallness of the initial data $u(0)$ \eqref{e:u0-small} follows directly, and we also obtain the energy gap \eqref{e:u-energy-gap}
    \begin{align*}
        &\|u(T)\|_2^2 - e^{-8\pi^2 T}\|u(0)\|_2^2 \\
        &\qquad \ge G - \left| \|u(T)\|_2^2 - \|v(T)\|_2^2 \right| - e^{-8\pi^2 T} \left| \|u(0)\|_2^2 - \|v(0)\|_2^2 \right| \ge \delta \lambda^{-1} >0
    \end{align*}
    as desired. This completes the proof.
\end{proof}

We prove these main propositions in the following sections.
\section{Approximate solutions}
\label{sec:approx}
In this section, we prove the properties of the approximate solutions $V$ and $v$ asserted in Propositions \ref{prop:W*W} and \ref{prop:v}. We first prove a technical lemma.
\begin{lemma}
    \label{lemma:E|W(t,l+k)-W(t,l)^p|}
    Let $t \in \bR$ and $l,k \in \bZ^2 \setminus \{0\}$ with $2|k| \le |l|$. Then for any $p \ge 1$,
    \[ \bE |\hatW(t,l+k) - \hatW(t,l)|^p \lesssim |k|^p |l|^{-2p}. \]
\end{lemma}

\begin{proof}
    The proof directly follows from Newton-Leibniz formula. For sake of completeness, we present the computation. We extend \eqref{e:hatW(t,k)} from $k \in \bZ^2 \setminus \{0\}$ to $\xi \in \bR^2 \setminus \{0\}$. Then Newton-Leibniz formula yields that
    \begin{align*}
        \left| \hatW(t,l+k) - \hatW(t,l) \right|
        &\le \int_0^1 \left| \partial_\theta \hatW(t,l+\theta k) \right| d\theta \\
        &\lesssim \int_0^1 \int_0^\infty \left| \partial_\theta \left( \bP_{l+\theta k} D(l+\theta k) e^{-4\pi^2 |l+\theta k|^2 r + 2\pi i \sqrt{2} (l_1+\theta k_1) (B_t-B_{t-r})} \right) \right| dr d\theta\\
        &\lesssim |k| \int_0^\infty e^{-c|l|^2 r}
        \left( 1+ |l|^2 r + |l| |B_t-B_{t-r}| \right) dr.
    \end{align*}
    The last inequality follows from $|l+\theta k| \lesssim |l|$. By Jensen's inequality, we get
    \begin{align*}
        \bE \left| \hatW(t,l+k) - \hatW(t,l) \right|^p
        &\lesssim |k|^p |l|^{-2p} \int_0^\infty e^{-c|l|^2 r}
        \left( 1 + (|l|^2 r)^p + |l|^p \bE |B_t-B_{t-r}|^p \right) d\tau \\
        &\lesssim |k|^p |l|^{-2p}
    \end{align*}
    as desired. In the last inequality, we use the fact that $\bE |B_t - B_{t-r}|^p \lesssim r^{p/2}$. This completes the proof.
\end{proof}

Now, we present the proof of Proposition \ref{prop:W*W}.
\begin{proof}[Proof of Proposition \ref{prop:W*W}]
    First, the statement \ref{item:W*W-diagonalized-error} follows from \eqref{e:|W(t,k)|<|k|^-1} as
    \begin{align*}
        \left| \bE(\hatW(t,l) \ringotimes \hatW(t,k-l)) -\Lambda(l) \right|
        &\le \bE \left( |\hatW(t,l)| |\hatW(t,k-l) - \hatW(t,-l)| \right) \\
        &\lesssim |l|^{-1} |k|^{-1} |l|^{-2} = |k|^{-1} |l|^{-3}. 
    \end{align*}
    In the second inequality, we also use Lemma \ref{lemma:E|W(t,l+k)-W(t,l)^p|} for $p=1$. This proves \ref{item:W*W-diagonalized-error}.

    Next, to prove \ref{item:Lambda-S1-int}, observe that $\Lambda_{12}(\xi_1,-\xi_2) = -\Lambda_{12}(\xi_1,\xi_2)$, so by symmetry, $\int_{\bS^1} \Lambda_{12}(\xi) d\sigma(\xi)$ vanishes, and so does $\Lambda_{21}$, since $\Lambda$ is symmetric. Moreover, as $\Lambda$ is trace free, we infer that $\int_{\bS^1} \Lambda(\xi) d\sigma(\xi) = c_* D$ with 
    \begin{align*}
        c_*
        &:= \frac{1}{2} \int_{\bS^1} D:\Lambda(\xi) d\sigma(\xi) = \int_{\bS^1} \frac{1}{4\pi^2 |\xi|^2(|\xi|^2+\xi_1^2)} \bP_\xi D\xi \ringotimes \bP_\xi D\xi d\sigma(\xi) \\
        &= -\int_0^{2\pi} \frac{\sin^2(2\theta) \cos(2\theta)}{8\pi^2 (1+\cos^2\theta)} d\theta = \int_0^{2\pi} \frac{\sin^2(2\theta) \cos^2(2\theta)}{16\pi^2 (1+\cos^2\theta) (1+\sin^2\theta)} d\theta > 0,
    \end{align*}
    where in the third equality, we use the change of variable $\xi=(\cos\theta,\sin\theta)$, and $\bP_\xi D\xi = \sin(2\theta)(\sin\theta,-\cos\theta)$. This proves \ref{item:Lambda-S1-int}.

    Finally, to prove \eqref{e:EW*W~N}, we compare the summation over the lattice points with the integration on the annulus $\{\xi \in \bR^2 : N \le |\xi| < 2N\}$. Indeed, denote by $Q_l$ the cube centered at $l$ with unit length, i.e., $Q_l := l + [-1/2,1/2)^2$. Observe that $\Lambda$ is homogeneous of degree $-2$, so for $N \le |l| < 2N$, we have $\sup_{\xi \in Q_l} |\nabla \Lambda(\xi)| \lesssim N^{-3}$, and the mean value theorem yields that
    \[ \left| \Lambda(l) - \int_{Q_l} \Lambda(\xi) d\xi \right| \lesssim N^{-3}. \]
    Moreover, notice that $\left| \left( \bigcup_{N \le |l| < 2N} Q_l \right) \setminus \{ \xi \in \bR^2 : N \le |\xi| < 2N \} \right| \lesssim N$ and $\sup_{\xi \in Q_l} |\Lambda(\xi)| \lesssim N^{-2}$, so we infer that
    \[ \left| \sum_{N \le |l| < 2N} \Lambda(l) - \int_{\{N \le |\xi| < 2N \}} \Lambda(\xi) d\xi \right| \lesssim N^{-1}. \]

    Using polar coordinates, homogeneity, and \ref{item:Lambda-S1-int}, we get that
    \[ \int_{\{N \le |\xi| < 2N \}} \Lambda(\xi) d\xi = \int_N^{2N} \frac{dr}{r} \int_{\bS^1} \Lambda(\omega) d\sigma(\omega) = c_*D\log 2. \]
    Thus, for $N \ge 2|k|$, we obtain \eqref{e:EW*W~N} as
    \begin{align*}
        &\left| \sum_{N \le |l| < 2N} \bE(\hatW(t,l) \ringotimes \hatW(t,k-l)) - c_* D \log 2 \right| \\
        &\quad \lesssim \left| \sum_{N \le |l| < 2N} \bE(\hatW(t,l) \ringotimes \hatW(t,k-l)) - \Lambda(l) \right| + \left| \sum_{N \le |l| < 2N} \Lambda(l) - c_* D \log 2 \right| \\
        &\quad \lesssim |k| \sum_{N \le |l| < 2N} |l|^{-3} + N^{-1} \lesssim |k| N^{-1}.
    \end{align*}
    In the last inequality, we also use \ref{item:W*W-diagonalized-error}. This completes the proof.
\end{proof}

Next, we present the proof of Proposition \ref{prop:v}.

\begin{proof}[Proof of Proposition \ref{prop:v}]
    First, consider \ref{item:v-C0L2}. By construction (cf. \eqref{e:v} and \eqref{e:W}), Parseval's identity yields that
    \begin{align*}
        \|v(t)\|_2^2 
        &= \sum_{k \ne 0} a(|k|)^2 |\hatV(t,k)|^2 = \sum_{k \ne 0} a(|k|)^2 |\hatW(t,k)|^2 \\
        &\lesssim \sum_{k \ne 0} a(|k|)^2 |k|^{-2} \lesssim \sum_{N \text{ dyadic}} a(N)^2 \sim\int_1^\infty a(r)^2\frac{dr}{r}\sim\lambda^{-1}.
    \end{align*}
    In the first inequality, we also use \eqref{e:|W(t,k)|<|k|^-1}. For a.s. $\omega \in \Omega$, one may pick a continuous Brownian path, so applying Lebesgue's dominated convergence theorem to \eqref{e:v} yields that $t \mapsto \hatv(t,k)$ is continuous for any $k \in \bZ^2 \setminus \{0\}$. Hence, the above absolute convergence of the series $\sum_k |\hatv(t,k)|^2$ implies that $t \mapsto v(t)$ is continuous from $\bR$ to $L^2$. This proves \ref{item:v-C0L2}.
    
    Next, to prove \ref{item:v-energy-E}, since $\hatW(t,-l) = \overline{\hatW(t,l)}$, taking the trace in \eqref{e:E(W*W(l))} yields that for any $t \ge 0$,
    \begin{align*}
        \bE\|v(t)\|_2^2
        &=\sum_{k \ne 0} a(|k|)^2 \bE|\hatW(t,k)|^2 = \sum_{k \ne 0} a(|k|)^2 \frac{|\bP_k Dk|^2}{4\pi^2 |k|^2 (|k|^2 + k_1^2)} \\ 
        &\sim \sum_{k \ne 0} a(|k|)^2 \frac{k_1^2 k_2^2}{|k|^4 (|k|^2 + k_1^2)} \gtrsim \sum_{\substack{N \text{ dyadic}\\ N \ge 8}} a(N)^2
        \gtrsim \int_8^\infty a(r)^2 \frac{dr}{r} \sim \lambda^{-1}.
    \end{align*}
    Observe that $\bE|\hatW(t,k)|^2$ is independent of $t$. This proves \ref{item:v-energy-E}.

    Finally, consider \ref{item:v*v(k)-a(k)D-error}. By construction (cf. \eqref{e:v}), for any $k \in \bZ^2 \setminus \{0\}$, we use paraproduct decomposition again to get
    \begin{align*}
        \bE \left( e^{2\pi ik \cdot X(t)} \widehat{v \ringotimes v}(t,k) \right) 
        &= \sum_l a(|l|) a(|k-l|) \bE \left( \hatW(t,l) \ringotimes \hatW(t,k-l) \right) \\
        &= \sum_{|l| < 2|k|} \dots + \sum_{|l| \ge 2|k|} \dots =: I_1 + I_2.
    \end{align*}
    The absolute convergence of the series is ensured by \ref{item:v-C0L2} and Cauchy-Schwarz inequality. Then we estimate these two terms separately.
    
    For $I_1$, as $|l|<2|k|$, using $|\hatW(t,l)| \lesssim |l|^{-1}$, direct computation shows that
    \begin{align*}
        |I_1|
        &\lesssim \sum_{|l|<2|k|} \frac{a(|l|) a(|k-l|)}{|l| |k-l|} \lesssim \sum_{\substack{|l|<2|k| \\ |l| \le |k-l|}} \frac{a(|l|) a(|k-l|)}{|l| |k-l|} \lesssim \frac{a(|k|)}{|k|} \sum_{0<|l|<2|k|} \frac{a(|l|)}{|l|} \\
        &\lesssim \frac{a(|k|)^2}{|k|^{1/2}} \sum_{0<|l|<2|k|} |l|^{-3/2} \lesssim a(|k|)^2 \sim (\lambda + \log|k|)^{-2}.
    \end{align*}
    The third inequality follows from $|k-l| \sim |k|$ as $|l| \le |k-l|$, and the fourth follows from $a(|l|) |l|^{1/2} \lesssim a(|k|) |k|^{1/2}$, since the function $r \mapsto a(r)r^{1/2}$ is increasing on $[1,\infty)$ when $\lambda \ge 2$.

    The estimates of $I_2$ follow from a verbatim adapation of the proof of \eqref{e:EW*W~N} in Proposition \ref{prop:W*W}. We only present the key estimates and leave the details to the reader. Let $N$ be an integer with $|N| \ge 2|k|$. For $N \le |l| < 2N$, notice that $|k-l| \sim |l| \sim N$, so the mean value theorem yields that $|a(|k-l|)-a(|l|)| \lesssim |k|a(N)/N$. Using $|\Lambda(l)| \lesssim |l|^{-2} \sim N^{-2}$, we have the diagonalized error (as in Proposition \ref{prop:W*W} \ref{item:W*W-diagonalized-error})
    \[ \left| a(|l|)a(|k-l|) \bE(\hatW(t,l) \ringotimes \hatW(t,k-l)) - a(|l|)^2 \Lambda(l) \right| \lesssim a(N)^2 |k| N^{-3}. \]
    Next, we compare the summation of $\Lambda(l)$ on the lattice points $\{l \in \bZ^2:N \le |l| < 2N\}$ with the integration of $\Lambda(\xi)$ on the annulus $\{\xi \in \bR^2:N \le |\xi| < 2N\}$. Indeed, recall that $Q_l = l+[-1/2,1/2)^2$, and direct computation shows that
    \[ \sup_{\xi \in Q_l} \left| a(|\xi|)^2 \Lambda(\xi) \right| \lesssim a(N)^2 N^{-2}, \quad \sup_{\xi \in Q_l} \left| \nabla(a(|\xi|)^2 \Lambda(\xi)) \right| \lesssim a(N)^2 N^{-3}. \]
    Thanks to Proposition \ref{prop:W*W} \ref{item:Lambda-S1-int}, the same reasoning as in the proof of \eqref{e:EW*W~N} implies that
    \[ \left|\sum_{N \le |l| < 2N} a(|l|)^2 \Lambda(l) - c_* D \int_N^{2N} a(r)^2 \frac{dr}{r} \right| \lesssim a(N)^2 N^{-1}. \]
    We also infer from \eqref{e:a-relation} that
    \[ \left| c_* \int_{2|k|}^\infty a(r)^2 \frac{dr}{r} - a(|k|) \right| = c_* \int_{|k|}^{2|k|} a(r)^2 \frac{dr}{r} \lesssim a(|k|)^2. \]
    Gathering these estimates yields that
    \[ |I_2 - a(|k|)D| \lesssim a(|k|)^2 + \sum_{\substack{N \text{ dyadic} \\ N \sim |l|}} a(N)^2 N^{-1} \lesssim a(|k|)^2 \sim (\lambda + \log|k|)^{-2} \]
    as desired. This proves \ref{item:v*v(k)-a(k)D-error} and completes the proof.
\end{proof}
\section{Estimates of the bilinear operator}
\label{sec:B-est}

This section is devoted to the estimates of the bilinear operator $B$ defined by \eqref{e:B}. We present the proof of Proposition \ref{prop:B-unbdd-C0L2}, showing that $B$ is not bounded in $C^0_t L^2_x$. We also demonstrate Proposition \ref{prop:H^s} to prove boundedness of $B$ in $\scrH^s$.

\subsection{Proof of Proposition \ref{prop:B-unbdd-C0L2}}
\label{ssec:pf-B-unbdd-C0L2}
The proof is a cheap version of the convex integration scheme with one single building block, which resembles the Mikado flows introduced by Daneri and Szekelyhidi \cite{Daneri-Szekelyhidi2017-Mikado}.

\begin{proof}[Proof of Proposition \ref{prop:B-unbdd-C0L2}]
    Let $\varphi \in C_c^\infty((-1/4,1/4))$ be a non-zero bump function. Write $\nabla^\perp := (-\partial_2, \partial_1)$. Consider the dilated stream function $\psi(x_1,x_2) := \varphi(2x_1) \varphi(x_2)$ and the building block
    \[ U := \nabla^\perp \psi = (-\varphi(2x_1) \varphi'(x_2), 2\varphi'(2x_1) \varphi(x_2)). \]
    The off-diagonal interaction vanishes since $\int_{\bR^2} U_1 U_2 = (\int_\bR \varphi \varphi')^2 = 0$. Direct computations shows that
    \[ \int_{\bR^2} U \ringotimes U dx = -\frac{3}{4} \|\varphi\|_2^2 \|\varphi'\|_2^2 D. \]

    Let $N \ge 1$ be a dyadic integer to be determined. Consider the stationary smooth function
    \[ u(x) := NU(Nx), \]
    which is divergence free, of mean zero, and satisfies $\|u\|_{C^0_t L^2_x} = \|U\|_2$. Compute that
    \[ |\widehat{u \ringotimes u}(k) - \widehat{u \ringotimes u}(0)| \lesssim |k| N^{-1} \int_{\bR^2} |x||U \ringotimes U(x)| dx \lesssim |k| N^{-1}. \]

    Notice that $|\bP_k Dk| = 2|k_1k_2|/|k|$. Then on a special sector $\{k \in \bZ^2:  0<k_1 \le k_2 \le 2k_1\}$, we have
    \[ |\bP_k \widehat{u \ringotimes u}(0) k| \ge \frac{3}{4} \|\varphi\|_2^2 \|\varphi'\|_2^2 |\bP_k Dk| = \frac{3}{2} \|\varphi\|_2^2 \|\varphi'\|_2^2 \frac{|k_1k_2|}{|k|} \ge \frac{3}{5} \|\varphi\|_2^2 \|\varphi'\|_2^2 |k|. \]
    As $\|\bP_k\| \le 1$, we infer that for $k \in \frakS := \{k \in \bZ^2:0<k_1 \le k_2 \le 2k_1,|k| \le cN\}$ with $c>0$ sufficiently small,
    \[ |\bP_k \widehat{u \ringotimes u}(k) k| \ge |\bP_k \widehat{u \ringotimes u}(0) k| - |\widehat{u \ringotimes u}(k)-\widehat{u \ringotimes u}(0)||k| \gtrsim |k|. \]

    By definition (cf. \eqref{e:B}), for $k \in \bZ^2 \setminus \{0\}$, we have
    \[ \widehat{B(u,u)}(t,k) = \frac{i}{2\pi |k|^2} (1-e^{-4\pi^2 |k|^2 t}) \bP_k \widehat{u \ringotimes u}(k) k. \]
    Gathering these estimates implies that for $k \in \frakS$,
    \[ |\widehat{B(u,u)}(T,k)| \gtrsim |k|^{-1}. \]
    Parseval's identity thus yields that
    \[ \|B(u,u)(T)\|_2^2 \gtrsim \log N. \]
    By arbitrariness of $N$, we conclude that $B$ is not bounded in $C([0,T];L^2(\bT^2))$. This completes the proof.
\end{proof}

\subsection{Proof of Proposition \ref{prop:H^s}}
\label{ssec:pf-H^s}
First consider \ref{item:H^s-embed-C0L2}. Note that
\begin{align*}
    \sum_{k \ne 0} |\hatf(t,k)|^2 
    &\lesssim \|f\|_{\scrH^s}^2 \sum_{k \ne 0} |k|^{-2} (\lambda+\log|k|)^{-2s} \\
    &\lesssim \|f\|_{\scrH^s}^2 \left( \lambda^{-2s} + \frac{\lambda^{1-2s}}{2s-1} \right) \lesssim \lambda^{1-2s} \|f\|_{\scrH^s}^2.
\end{align*}
By construction, the Fourier coefficients $t \mapsto \hatf(t,k)$ are continuous. Then again Lebesgue's dominated convergence theorem implies that $f \in C^0_t L^2_x$, and Parseval's identity yields that
\[ \|f\|_{C^0_t L^2_x} \lesssim \lambda^{1/2-s} \|f\|_{\scrH^s}. \]
This proves \ref{item:H^s-embed-C0L2}.

Next, to prove \ref{item:H^s-B-est}, notice that for any $k \in \bZ^2 \setminus \{0\}$,
\begin{align*}
    |k| (\lambda+\log|k|)^s |\widehat{B(f,g)}(t,k)|
    &\lesssim |k| (\lambda+\log|k|)^s \int_0^t e^{-4\pi^2 |k|^2 (t-\tau)} |k| |\widehat{f \otimes g}(\tau,k)| d\tau \\
    &\lesssim \|f\|_{\scrH^1} \|g\|_{\scrH^s} \sum_l \frac{1}{|l||k-l|}\frac{1}{\lambda+\log|l|}
    \left( \frac{\lambda+\log|k|}{\lambda+\log|k-l|} \right)^s.
\end{align*}
We split the series into two parts, $|l| \wedge |k-l| < |k|$ and $|l| \wedge |k-l| \ge |k|$, denoted by $I_1$ and $I_2$, respectively.

For $I_1$, observe that $|l| \wedge |k-l| < |k|$ implies $|l| \vee |k-l| \sim |k|$. Taking the dyadic decomposition, we have
\begin{align*}
    I_1 
    &\lesssim \sum_{\substack{N \text{ dyadic}\\ N \lesssim |k|}} \sum_{N \le |l| \wedge |k-l| < 2N} \frac{1}{|k|N} \frac{1}{\lambda+\log(|l| \vee |k-l|)} \left( \frac{\lambda+\log|k|}{\lambda+\log(|l| \wedge |k-l|)} \right)^s \\
    &\lesssim \sum_{\substack{N \text{ dyadic}\\ N \lesssim |k|}} \frac{N^2}{|k|N} \frac{1}{\lambda+\log |k|} \left( \frac{\lambda+\log|k|}{\lambda+\log N} \right)^s \lesssim \frac{1}{\lambda+\log |k|} \lesssim \lambda^{-1} \lesssim s^{-1}.
\end{align*}
In the third inequality, we use the fact that
\[ \left( \frac{\lambda+\log|k|}{\lambda+\log N} \right)^s = \left( 1+\frac{\log|k|/N}{\lambda+\log N} \right)^s \le \exp\left( \frac{s}{\lambda} \log\frac{|k|}{N} \right) \le \left( \frac{|k|}{N} \right)^{1/2}. \]
The last inequality follows from $\lambda \ge 2s$.

For $I_2$, notice that $|l| \wedge |k-l| \ge |k|$ implies $|l| \sim |k-l|$. Again, taking the dyadic decomposition yields that
\[ I_2 \lesssim \sum_{\substack{N \text{ dyadic}\\ N \gtrsim |k|}} \sum_{N \le |l| \le 2N} \frac{1}{N^2} \frac{(\lambda+\log |k|)^s}{(\lambda+\log N)^{s+1}} \lesssim \frac{1}{\lambda+\log |k|} + \frac{1}{s} \lesssim s^{-1}. \]
Gathering these estimates yields \eqref{e:B-est-H^1*H^s}. The estimate \eqref{e:B-est-H^s} thus also directly follows from \eqref{e:B-est-H^1*H^s} and $\|g\|_{\scrH^1} \le \lambda^{1-s} \|g\|_{\scrH^s}$. This proves \ref{item:H^s-B-est} and completes the proof.
\section{Refined approximate solutions}
\label{sec:refined-approx}
We prove Proposition \ref{prop:tilv} by iteration as described in Section \ref{sec:mechanism}. Define $v_0:=0$, $v_1=w_1=v$, and $v_{n+1}=v_n+w_{n+1}$ for $n \ge 1$, where the velocity perturbation $w_{n+1}$ is given by \eqref{e:wn+1} as
\[ w_{n+1} = -\Phi(v_n) - V_n, \quad \hatV_n(t,k) =b_n(|k|) \hatV(t,k), \]
as in \eqref{e:Vn}. Then \eqref{e:Phi(vn+1)} becomes
\begin{equation}
    \label{e:Phi-refined}
    \Phi(v_{n+1}) = -V_n + \tilB(v,w_{n+1}) + \tilB(w_{n+1},v) + \Phirem,
\end{equation}
where the \emph{remaining error} $\Phirem$ is given by
\[ \boxed{\Phirem := \tilB(v_n-v,w_{n+1}) + \tilB(w_{n+1},v_{n+1}-v)}. \]
As asserted, we shall pick the weight $b_n$ so that the main error $-V_n + \tilB(v,w_{n+1}) + \tilB(w_{n+1},v)$ becomes smaller. More precisely, we shall make each iteration gain an extra factor $a(|k|)$ up to logarithms.

To this end, we decompose the Fourier coefficient of $v\ringotimes w_{n+1}$ (in the moving frame) into its expectation and fluctuation. The principal part of the expectation determines $b_n$. To estimate the fluctuation, we use independence of Brownian increments on disjoint intervals. For simplicity, in the moving frame, we define the Fourier coefficients of $f$ by
\[ \cF_k(f)(t):=e^{2\pi i k\cdot X(t)}\hatf(t,k), \quad k \in \bZ^2, \]
and the Duhamel operator $\cL_k$ by
\begin{equation}
    \label{e:cL}
    \cL_k(g)(t) := 2\pi i \bP_k \int_{-\infty}^t e^{-4\pi^2 |k|^2 (t-s) + 2\pi i k \cdot (X(t)-X(s))} g(s,k) k ds.
\end{equation}
Thus, we have
\begin{equation}
    \label{e:Fk_B(v,wn+1)}
    \cF_k(\tilB(v,w_{n+1})) = \cL_k(\cF_k(v \ringotimes w_{n+1})).
\end{equation}

\subsection{Decomposition of the error stress}
\label{ssec:decomp-Phi}
First, we decompose $\cF_k(v \ringotimes w_{n+1})$. Write
\[ \cF_k(v \ringotimes w_{n+1}) = \sum_l \cF_{l+k}(v) \ringotimes \cF_{-l}(w_{n+1}) =: \sum_l Y_{l,k}. \]
For simplicity, write $Y_l:=Y_{l,0}$ for $k=0$. Take the expectation-fluctuation decomposition, high-low frequency decomposition, and diagonalization. Namely, let $\chi \in C^\infty([0,\infty);[0,1])$ be a bump function with $\chi=1$ on $[0,4]$ and $\chi=0$ on $[8,\infty)$. Write $\chi_\rho(\xi) := \chi(|\xi|/\rho)$ for $\rho \ge 1$ and $\xi \in \bR^2$. Thus, we have
\begin{equation}
    \label{e:decomp-Fk_v*wn+1}
    \begin{aligned}
        \cF_k(v \ringotimes w_{n+1}) 
        &= \sum_l (Y_{l,k}-\bE Y_{l,k}) + \sum_l \chi_{|k|}(l) \bE Y_{l,k} \\
        &\quad + \sum_l (1-\chi_{|k|}(l)) \bE(Y_{l,k} - Y_l) + \sum_l (1-\chi_{|k|}(l))\bE Y_l  \\
        &=: \varphi_\fluc + \varphi_\low + \varphi_{\diag} + \zeta_{|k|}(w_{n+1}).
    \end{aligned}
\end{equation}
Here, $\varphi_\fluc$ denotes the fluctuation, $\varphi_\low$ denotes the low-frequency error, $\varphi_{\diag}$ denotes diagonalization error, and $\zeta_{|k|}(w_{n+1})$ is the principal part. More generally, write
\[ \zeta_\rho(f) := \sum_l (1-\chi_\rho(l)) \bE(\hatv(t,l) \ringotimes \hatf(t,-l)). \]

Now we decompose $\tilB(v,w_{n+1})$ via \eqref{e:Fk_B(v,wn+1)}. We claim that
\[ \cL_k(\zeta_{|k|}(w_{n+1}))(t) = -\zeta_{|k|}(w_{n+1}) D \hatW(t,k). \]
Indeed, \eqref{e:hatW(t,k)} yields that $\cL_k(D)(t) = -\hatW(t,k)$. We show that
\begin{equation}
    \label{e:zeta=cD}
    \zeta_{|k|}(w_{n+1}) = cD, \quad c \in \bR.
\end{equation}
Thus, since $D^2=\bI$, the claim follows as
\[ \cL_k(\zeta_{|k|}(w_{n+1}))(t) = \zeta_{|k|}(w_{n+1}) D \cL_k(D)(t) = -\zeta_{|k|}(w_{n+1}) D \hatW(t,k). \]

To verify \eqref{e:zeta=cD}, we first show that $\zeta_{|k|}(w_{n+1})$ is independent of time. Indeed, since $(B_t-B_{t-r})_{r \ge 0}$ is a standard Brownian motion for any $t \ge 0$, we infer from \eqref{e:hatW(t,k)} and \eqref{e:Vn} that the joint distribution of
\[ \cF_l(v)(t) = a(|l|)\hatW(t,l) \]
and
\[ \cF_{-l}(w_{n+1})(t) = \cF_{-l}(-\Phi(v_n)-V_n) = \cF_{-l}(-v_n-\tilB(v_n,v_n)-V_n) \]
is independent of $t$, and so is $\zeta_{|k|}(w_{n+1})$. Then observe that $\zeta_{|k|}(w_{n+1})$ is trace free and invariant under the conjugate of $D$, i.e., $D \zeta_{|k|}(w_{n+1}) D = \zeta_{|k|}(w_{n+1})$. This proves \eqref{e:zeta=cD}.

Using \eqref{e:Fk_B(v,wn+1)} and \eqref{e:Phi(vn+1)}, we have the decomposition of $\Phi(v_{n+1})$ in the moving frame as
\begin{align*}
    \cF_k(\Phi(v_{n+1})) 
    &= -\cF_k(V_n) + \cF_k (\tilB(v,w_{n+1}) + \tilB(w_{n+1},v)) + \cF_k(\Phirem) \\
    &= -b_n(|k|) \hatW(t,k) - 2\zeta_{|k|}(w_{n+1}) D \hatW(t,k) \\
    &\quad + \cF_k(\Phifluc + \Philow + \Phidiag + \Phirem),
\end{align*}
where we define the \emph{fluctuation error} $\Phifluc$, \emph{low-frequency error} $\Philow$, and \emph{diagonalization error} $\Phidiag$ by
\[ \boxed{\cF_k(\Phi_j) := \cL_k(\varphi_j + \varphi_j^T)}, \quad j = \fluc, \low, {\diag}. \]

Let us further exploit the cancellation of the main part by picking appropriate weight $b_n$. As $w_{n+1} = -\Phi(v_n)-V_n$, \eqref{e:hatW(t,k)} and \eqref{e:Vn} imply that
\[ \zeta_{|k|}(V_n) = \sum_l (1-\chi_{|k|}(l)) \bE(\hatv(t,l) \ringotimes \hatV_n(t,-l)) = \sum_l (1-\chi_{|k|}(l)) a(|l|)b_n(|l|) \Lambda(l). \]
We also approximate this summation over lattice points $l \in \bZ^2 \setminus \{0\}$ by the integration over $\xi \in \bR^2 \setminus \{0\}$. Using Proposition \ref{prop:W*W} \ref{item:Lambda-S1-int}, the extension error is represented by
\[ \varphi_{\ext} := \sum_l (1-\chi_{|k|}(l)) a(|l|) b_n(|l|) \Lambda(l) - c_* D \int_{|k|}^\infty a(r) b_n(r) \frac{dr}{r}. \]
Define the \emph{extension error} $\Phiext$ by
\[ \boxed{\cF_k(\Phiext)(t) := 2\varphi_{\ext} D \hatW(t,k)}. \]
Then we have the decomposition of the principal part as
\begin{align*}
    &-b_n(|k|) \hatW(t,k) - 2\zeta_{|k|}(w_{n+1}) D \hatW(t,k) \\
    &\quad = 2 \left( -\frac{1}{2} b_n(|k|)D + \zeta_{|k|}(\Phi(v_n)) + c_* D \int_{|k|}^\infty a(r) b_n(r) \frac{dr}{r} \right) D\hatW(t,k) + \cF_k(\Phiext).
\end{align*}

Therefore, we pick $b_n$ so that
\begin{equation}
    \label{e:bn-eq}
    \frac{1}{2} b_n(\rho) D = \zeta_\rho(\Phi(v_n)) + c_*D \int_\rho^\infty a(r)b_n(r) \frac{dr}{r}, \quad \rho \ge 1.
\end{equation}
The existence of solutions $b_n$ to \eqref{e:bn-eq} is presented below in Lemma \ref{lemma:iteration} \ref{item:bn}. This concludes the decomposition of the error as
\begin{equation}
    \label{e:decomp-Phi(vn+1)}
    \Phi(v_{n+1}) = \Phiext + \Phifluc + \Philow + \Phidiag + \Phirem, \quad n \ge 1.
\end{equation}

\subsection{The solution class}
\label{ssec:Am}
Let us introduce a function space $\scrA_n$ for quantitative estimates of the iteration. Let $\tau>0$ and $Y$ be a random variable. Write
\[ Y^\tau(t) := \bE(Y(t) \mid (B_t-B_{t-r})_{0 \le r \le \tau}). \]
Since Brownian increments on disjoint intervals are independent, we know that $Y^\tau(t)$ and $Y^\tau(s)$ are independent for $|t-s| \ge \tau$. The function space controls both $Y$ and $Y-Y^\tau$. Write
\[ \ell_p(\rho) := \log(\lambda+2+p+\log\rho), \quad p \ge 0, \quad \rho \ge 1. \]

\begin{definition}[$\scrA_n$ space]
    \label{def:An}
    Let $n \ge 1$. Let $f$ be a divergence-free vector field of mean zero, with almost surely continuous Fourier coefficients. We say $f$ belongs to the space $\scrA_n$ if there exists $\beta \ge 0$ so that for any $p \ge 2$, $k \in \bZ^2 \setminus \{0\}$, $t \in \bR$, and $\tau>0$,
    \begin{align}
        \label{e:An-sup-time}
        \left\| \sup_{t \le s \le t+1} |\cF_k(f)(s)| \right\|_{L^p} &\lesssim \frac{a(|k|)^n}{|k|} \ell_p(|k|)^\beta, \\
        \label{e:An-t-tau-difference}
        \|\cF_k(f)(t)-\cF_k^\tau(f)(t)\|_{L^p} &\lesssim \frac{a(|k|)^n}{|k|} \ell_p(|k|)^\beta (|k| \sqrt\tau)^{-1/2}.
    \end{align}
\end{definition}

\begin{lemma}[Iteration estimates]
    \label{lemma:iteration}
    Let $n \ge 1$.
    \begin{enumerate}[label=\normalfont(\roman*)]
        \item \label{item:v-Phiv}
        $v_1=w_1=v \in \scrA_1$ and $\Phi(v) \in \scrA_2$.
        
        \item \label{item:bn} 
        If $\Phi(v_n)\in\scrA_{n+1}$, then \eqref{e:bn-eq} has a solution $b_n$ so that
        \[ V_n \in\scrA_{n+1}, \quad \Phiext \in \scrA_{n+2}. \]
        
        \item \label{item:products} 
        If $w_{n+1} \in \scrA_{n+1}$ and $v_n-v \in \scrA_2$, then
        \[ \Philow, \Phidiag, \Phirem, \Phifluc \in \scrA_{n+2}. \]
    \end{enumerate}
\end{lemma}

The proof of Lemma \ref{lemma:iteration} is deferred to Section \ref{ssec:pf-lemma-iteration}. Admitting this lemma, we present the proof of Proposition \ref{prop:tilv}.

\begin{proof}[Proof of Proposition \ref{prop:tilv} admitting Lemma \ref{lemma:iteration}]
    First, we claim that
    \begin{equation}
        \label{e:vn-v&Phi(vn)}
        v_n-v \in \scrA_2, \quad \Phi(v_n) \in \scrA_{n+1}, \quad n \ge 1.
    \end{equation}
    Indeed, we prove it by induction. For $n=1$, it directly follows from $v_1-v=0$ and Lemma \ref{lemma:iteration} \ref{item:v-Phiv}. Assume that it holds for $n$. Let us verify it for $n+1$. Pick $b_n$ as in Lemma \ref{lemma:iteration} \ref{item:bn}. Then we have $w_{n+1} = -\Phi(v_n)-V_n \in \scrA_{n+1}$ and hence, $v_{n+1}-v = (v_n-v) + w_{n+1} \in \scrA_2$. Moreover, \eqref{e:decomp-Phi(vn+1)} and Lemma \ref{lemma:iteration} \ref{item:bn} and \ref{item:products} directly imply that $\Phi(v_{n+1}) \in \scrA_{n+2}$. This verifies the claim.

    Next, we show that for any $n \ge 1$ and $f \in \scrA_n$,
    \begin{equation}
        \label{e:Ef_Hn-1-by-An}
        \bE\|f\|_{\scrH^{n-1}} \lesssim \lambda^{-1} \log^\beta(\lambda+2).
    \end{equation}
    Indeed, pick $p = \lambda + \log|k|$. Since $|\hatf| = |\cF_k(f)|$ and $\ell_p(|k|)^\beta/p \lesssim \lambda^{-1} \log^\beta(\lambda+2)$, we infer from \eqref{e:An-sup-time} that there exists a universal constant $C$ so that
    \[ |k| p^{n-1} \left\| \sup_{0\le t\le T} |\hatf(t,k)| \right\|_{L^p} \le C \lambda^{-1} \log^\beta(\lambda+2). \]
    By Definition \ref{def:H^s}, Chebyshev's inequality yields that for $\eta \ge e^3$,
    \[ \bfP\left( \|f\|_{\scrH^{n-1}} > \eta C\lambda^{-1} \log^\beta(\lambda+2) \right) \le \sum_{k} \eta^{-\lambda-\log|k|} \le \eta^{-2} \sum_{k} |k|^{-3}. \]
    Thus, \eqref{e:Ef_Hn-1-by-An} follows by taking integration on $\eta$ on both sides.

    Let us finish the proof. Let $s \ge 2$. Pick $n := \lceil s \rceil$ and $\tilv := v_n$. Then \eqref{e:vn-v&Phi(vn)} yields that $\tilv-v\in\scrA_2$ and $\Phi(\tilv)\in\scrA_{n+1}$. Then applying \eqref{e:Ef_Hn-1-by-An} to $\tilv-v$ and $\Phi(\tilv)$, we get that there exists some $\alpha$ depending only on $s$ so that
    \[ \bE\left( \|\tilv-v\|_{\scrH^1} + \|\Phi(\tilv)\|_{\scrH^s} \right) \lesssim \lambda^{-1} \log^\alpha(\lambda+2). \]
    Moreover, Proposition \ref{prop:H^s} \ref{item:H^s-embed-C0L2} yields that
    \[ \lambda^{1/2} \|\tilv-v\|_{C^0_tL^2_x} \lesssim \|\tilv-v\|_{\scrH^1}. \]
    The implicit constants do not depend on $\lambda$, so we conclude $\sup_{\lambda \ge 2} \bE\Psi < \infty$. This proves \ref{item:tilv-EPsi}.
    
    Finally, to prove \ref{item:tilv-C0L2}, we apply the same reasoning on $[-T,T]$ for $T>0$ to get $\tilv-v \in C(\bR;L^2)$. Then we invoke Proposition \ref{prop:v} \ref{item:v-C0L2} to get that $v$ lies in $C(\bR;L^2)$ almost surely, and so does $\tilv$. This completes the proof.
\end{proof}

\subsection{Proof of Lemma \ref{lemma:iteration}}
\label{ssec:pf-lemma-iteration}
First, consider \ref{item:v-Phiv}. We prove $v \in \scrA_1$ here and defer $\Phi(v) \in \scrA_2$ to the end of the proof. Let us verify the conditions in Definition \ref{def:An} term by term. It is obvious that $v$ is divergence free and of mean zero. Proposition \ref{prop:v} \ref{item:v-C0L2} says that the Fourier coefficients of $v$ is almost surely continuous. 

Then we verify \eqref{e:An-sup-time}. Note that $\cF_k(v)(s) = a(|k|)\hatW(s,k)$. Taking $n=1$ and $\beta=0$, we get \eqref{e:An-sup-time} from the pointwise bound \eqref{e:|W(t,k)|<|k|^-1} as
\[ \left\| \sup_{t \le s \le t+1} |\cF_k(v)(s)| \right\|_{L^p} \lesssim \frac{a(|k|)}{|k|}. \]

To prove \eqref{e:An-t-tau-difference}, observe that conditioning on $(B_t-B_{t-r})_{0 \le r \le \tau}$ preserves the integral on $[0,\tau]$ in \eqref{e:hatW(t,k)}. Since the modulus of the integrand is deterministic, we have that almost surely,
\begin{equation}
    \label{e:W-tail}
    \begin{aligned}
        |\cF_k(v)(t)-\cF_k^\tau(v)(t)|
        &= a(|k|) |\hatW(t,k)-\hatW^\tau(t,k)| \\
        &\lesssim a(|k|)|\bP_k Dk| \int_\tau^\infty e^{-4\pi^2 |k|^2 r} dr \lesssim \frac{a(|k|)}{|k|}(|k| \sqrt{\tau})^{-1/2}.
    \end{aligned}
\end{equation}
Thus, \eqref{e:An-t-tau-difference} also holds for $n=1$ and $\beta=0$. This proves $v \in \scrA_1$. 

\medskip

Next, consider \ref{item:bn}. To construct the solution $b_n$ to \eqref{e:bn-eq}, we first observe that the same reasoning as for \eqref{e:zeta=cD} yields that $\zeta_\rho(\Phi(v_n)) = c_n(\rho) D$, where $c_n(\rho) \in \bR$ is independent of $t$. Thus, it suffices to solve the following integral equation
\begin{equation}
    \label{e:bn-eq-integral}
    \frac{1}{2} b_n(\rho) = c_n(\rho) + c_* \int_\rho^\infty a(r)b_n(r) \frac{dr}{r}.
\end{equation}
To solve \eqref{e:bn-eq-integral}, we need to exploit the properties of the coefficients $c_n(\rho)$. By assumption, as $\Phi(v_n) \in \scrA_{n+1}$, applying Cauchy-Schwarz inequality and \eqref{e:An-sup-time} for $p=2$ yields that
\begin{equation}
    \label{e:cn-est}
    \begin{aligned}
        |c_n(\rho)| &\lesssim \sum_{|l| \ge 4\rho} \left|\bE\big(\hatv(t,l) \ringotimes \widehat{\Phi(v_n)}(t,-l)\big)\right|
        \lesssim \sum_{|l| \ge 4\rho} \frac{a(|l|)^{n+2}}{|l|^2} \ell_0(|l|)^\beta \\
        &\lesssim \sum_{|l| \ge 4\rho} \frac{a(|l|)^2}{|l|^2}
        \lesssim \int_\rho^\infty a(r)^2 \frac{dr}{r} \lesssim a(\rho) \to 0 \quad \text{as } \rho \to \infty.
    \end{aligned}
\end{equation}
In the first inequality, we use the fact that the factor $1-\chi_\rho(l)$ vanishes for $|l| \le 4\rho$. In the third inequality, we use $a^n\ell_0^\beta \lesssim 1$ by \eqref{e:a}. Moreover, as $\supp\chi' \subset [4,8]$, we have
\begin{equation}
    \label{e:cn'}
    \begin{aligned}
        |\rho c_n'(\rho)| &\lesssim \sum_{4\rho \le |l| \le 8\rho} \frac{|l|}{\rho}\left| \chi'\left(\frac{|l|}{\rho}\right) \right| \left|\bE(\hatv(t,l) \ringotimes \widehat{\Phi(v_n)}(t,-l))\right| \\
        &\lesssim a(\rho)^{n+2} \ell_0(\rho)^\beta \sum_{4\rho \le |l| \le 8\rho} \frac{1}{|l|^2} \lesssim a(\rho)^{n+2}\ell_0(\rho)^\beta.
    \end{aligned}
\end{equation}
The same reasoning also implies that $c_n$ is smooth.

Then we may differentiate \eqref{e:bn-eq-integral} to get the ODE
\begin{equation}
    \label{e:bn-ODE}
    b_n'(\rho) + \frac{2c_*a(\rho)}{\rho} b_n(\rho) = 2c_n'(\rho).
\end{equation}
For any $b_n(1) \in \bR$, Picard's theorem yields that there exists a unique solution to \eqref{e:bn-ODE} on $[1,\infty)$. To get $V_n \in \scrA_{n+1}$ and $\Phiext \in \scrA_{n+2}$, we pick
\begin{equation}
    \label{e:bn-ODE-data}
    b_1(1) := 0, \quad b_n(1) := -2a(1)^2 \int_1^\infty \frac{c_n'(r)}{a(r)^2} dr, \quad n \ge 2.
\end{equation}
The integral converges absolutely since \eqref{e:cn'} yields that $|c_n'|/a^2 \lesssim a^n\ell_0^\beta/\rho$. We claim that such $b_n$ satisfies the bounds
\begin{equation}
    \label{e:bn-bound}
    |b_n(\rho)| \lesssim a(\rho)^{n+1}\ell_0(\rho)^{\beta+1}, \quad \rho \ge 1.
\end{equation}
Indeed, we infer from \eqref{e:a} that $\rho a'=-c_*a^2$ and hence from \eqref{e:bn-ODE} that
\[ \left(\frac{b_n}{2a^2}\right)' = \frac{c_n'}{a^2}. \]
For $n=1$, using $b_1(1)=0$ and \eqref{e:cn'}, we take the integration on both sides to get
\[ \frac{|b_1(\rho)|}{2a(\rho)^2} \lesssim \int_1^\rho \frac{|c_n'(r)|}{a(r)^2} dr \lesssim \ell_0(\rho)^\beta \int_1^\rho a(r) \frac{dr}{r} \lesssim \ell_0(\rho)^\beta \log\frac{\lambda+\log\rho}{\lambda} \lesssim \ell_0(\rho)^{\beta+1}. \]
For $n \ge 2$, the same reasoning by \eqref{e:bn-ODE-data} and \eqref{e:cn'} implies that
\begin{equation}
    \label{e:sum-a}
    \begin{aligned}
        \frac{|b_n(\rho)|}{2a(\rho)^2} 
        &= \left| \int_\rho^\infty \frac{c_n'(r)}{a(r)^2} dr \right|
        \lesssim \int_\rho^\infty a(r)^n \ell_0(r)^\beta \frac{dr}{r} \\
        &\lesssim a(\rho)^{1/2} \ell_0(\rho)^\beta \int_\rho^\infty a(r)^{n-1/2} \frac{dr}{r}
        \lesssim a(\rho)^{n-1} \ell_0(\rho)^\beta.
    \end{aligned}
\end{equation}
This verifies the claim \eqref{e:bn-bound}.

Note that \eqref{e:bn-bound} implies that $b_n$ tends to 0 as $\rho \to \infty$, and so does $c_n$, due to \eqref{e:cn-est}. Thus, integrating the ODE \eqref{e:bn-ODE} from $\rho$ to infinity yields that the unique $b_n$ to the ODE \eqref{e:bn-ODE} with initial data \eqref{e:bn-ODE-data} satisfies \eqref{e:bn-eq-integral}.

To show $V_n \in \scrA_{n+1}$, notice that since $b_n$ is deterministic, we have
\[ \cF_k(V_n) = \frac{b_n(|k|)}{a(|k|)} \cF_k(v), \quad \cF_k^\tau(V_n) = \frac{b_n(|k|)}{a(|k|)} \cF_k^\tau(v). \]
Using $v \in \scrA_1$ (see \ref{item:v-Phiv}), one can easily deduce \eqref{e:An-sup-time} and \eqref{e:An-t-tau-difference} for $V_n$ from \eqref{e:bn-bound}. This proves $V_n \in \scrA_{n+1}$.

Let us verify $\Phiext \in \scrA_{n+2}$. We use the mean value theorem to compare the summation over lattice points and integration over squares in $\varphi_\ext$. Indeed, we get from \eqref{e:cn'}, \eqref{e:bn-ODE}, and \eqref{e:bn-bound} that
\[ \rho |b_n'| \le 2\rho |c_n'| + 2c_* a |b_n| \lesssim a^{n+2} \ell_0^{\beta+1}. \]
Notice that the factor $1-\chi_{|k|}(l)$ does not vanish on the unit square centered at $l$ only if $|l| \ge 3|k|$. As $|\xi||\nabla\chi_{|k|}(\xi)| \lesssim 1$ and $|\Lambda(\xi)|+|\xi||\nabla\Lambda(\xi)| \lesssim |\xi|^{-2}$ by homogeneity, applying the mean value theorem on each square and Proposition \ref{prop:W*W} \ref{item:Lambda-S1-int} yields that
\begin{align*}
    |\varphi_{\ext}| &\lesssim \left(\sum_{|l| \ge 3|k|} \frac{1}{|l|^3} + \int_{|k|}^{8|k|} \frac{dr}{r}\right)
    \sup_{r \ge |k|} a(r)\big(|b_n(r)|+r|b_n'(r)|\big) \\
    &\lesssim a(|k|)^{n+2}\ell_0(|k|)^{\beta+1}.
\end{align*}
The integral $\int_{|k|}^{8|k|} \frac{dr}{r}$ comes from the cut-off. The last inequality follows from \eqref{e:bn-bound} and the same reasoning as in \eqref{e:sum-a}.

Moreover, the same reasoning as in \eqref{e:zeta=cD} shows that $\varphi_{\ext}=cD$ for some $c \in \bR$ independent of $t$. Thus, we get
\[ \cF_k(\Phiext) = 2c\hatW(\cdot,k) = \frac{2c}{a(|k|)} \cF_k(v), \]
with $|c| \lesssim a(|k|)^{n+2} \ell_0(|k|)^{\beta+1}$. The same argument as for $V_n$ thus concludes $\Phiext \in \scrA_{n+2}$. This proves \ref{item:bn}.

\medskip

Finally, consider \ref{item:products}. We first present a lemma on product estimates adapted to the $\scrA_n$ class.

\begin{lemma}[Product estimates]
    \label{lemma:product-est}
    Let $m,n \ge 1$, $f \in \scrA_m$, and $g \in \scrA_n$. Then there exists $\beta \ge 0$ so that for any $t \in \bR$, $k \in \bZ^2 \setminus \{0\}$ and $p \ge 2$, the product
    \[ Y_{l,k} := \cF_{l+k}(f) \ringotimes \cF_{-l}(g) \]
    satisfies the estimates
    \begin{align}
        \label{e:sum-products}
        \sum_l \|Y_{l,k}(t)\|_{L^p} &\lesssim a(|k|)^{m+n-1} \ell_p(|k|)^\beta, \\
        \label{e:sum-low}
        \sum_{|l| \le 8|k|} \|Y_{l,k}(t)\|_{L^p} &\lesssim a(|k|)^{m+n} \ell_p(|k|)^\beta.
    \end{align}
    Moreover, the fluctuation $h := \cF_k(f \ringotimes g) - \bE\cF_k(f \ringotimes g)$ satisfies that
    \begin{equation}
        \label{e:product-fluc-Am+n}
        \cL_k(h) \in \scrA_{m+n}.
    \end{equation}
\end{lemma}

The proof of Lemma \ref{lemma:product-est} is deferred to Section \ref{ssec:pf-product-est}. Admitting Lemma \ref{lemma:product-est}, we finish the proof of \ref{item:products}. 

First, we prove $\Phifluc \in \scrA_{n+2}$. Apply Lemma \ref{lemma:product-est} with $f=v \in \scrA_1$, $g=w_{n+1} \in \scrA_{n+1}$. By \eqref{e:decomp-Fk_v*wn+1}, the fluctuation $h$ exactly coincides with $\varphi_\fluc$. Thus, \eqref{e:product-fluc-Am+n} directly yields that $\Phifluc = \cL_k(h)+\cL_k(h^T) \in \scrA_{n+2}$.

Next, we show $\Philow \in \scrA_{n+2}$. Applying Lemma \ref{lemma:product-est} with the same $f$ and $g$ as above, we get from \eqref{e:sum-low} (for $p=2$) that
\[ |\varphi_\low| \le \sum_{|l|\le 8|k|} \|Y_{l,k}\|_{L^2} \lesssim a(|k|)^{n+2} \ell_2(|k|)^\beta \lesssim a(|k|)^{n+2} \ell_0(|k|)^\beta. \]
Notice that by \eqref{e:decomp-Fk_v*wn+1}, $\varphilow$ is deterministic. The randomness in $\cF_k(\Philow) = \cL_k(\varphilow + \varphilow^T)$ only comes from the phase $e^{2\pi ik \cdot (X(t)-X(s))}$ in \eqref{e:cL}. Thus, the same computation as in \eqref{e:W-tail} yields that almost surely,
\begin{equation}
    \label{e:low-Duhamel}
    \begin{aligned}
        \sup_{t\le s\le t+1}|\cF_k(\Philow)(s)| &\lesssim \frac{1}{|k|}\sup_s|\varphi_\low(s,k)|, \\
        |\cF_k(\Philow)(t)-\cF_k^\tau(\Philow)(t)| &\lesssim \frac{1}{|k|} (|k|\sqrt\tau)^{-1/2} \sup_s|\varphi_\low(s,k)|.
    \end{aligned}
\end{equation}
Thus \eqref{e:An-sup-time} and \eqref{e:An-t-tau-difference} follow from the fact that $\ell_0 \le \ell_p$. It is clear that the coefficients in \eqref{e:cL} are continuous in time and orthogonal to $k$, so $\Philow$ is divergence free. This proves $\Philow \in \scrA_{n+2}$.

To prove $\Phidiag \in \scrA_{n+2}$, we notice that $\cF_l(v) = a(|l|) \hatW(\cdot,l)$ and $ra'(r) = -c_* a(r)^2$. For $|l| \ge 4|k|$, using Lemma \ref{lemma:E|W(t,l+k)-W(t,l)^p|} for $p=2$ and \eqref{e:|W(t,k)|<|k|^-1}, we get
\[ \|\cF_{l+k}(v)-\cF_l(v)\|_{L^2} \lesssim \frac{|k|}{|l|^2} a(|l|) + \frac{1}{|l|} |a(|l+k|)-a(|l|)| \lesssim \frac{|k|}{|l|^2} a(|l|). \]
Thus, applying \eqref{e:An-sup-time} to $v \in \scrA_1$ and $w_{n+1} \in \scrA_{n+1}$, we get from Cauchy-Schwarz inequality that
\begin{align*}
    |\varphi_{\diag}| 
    &\le \sum_{|l|\ge 4|k|} \|\cF_{l+k}(v)-\cF_l(v)\|_{L^2} \|\cF_{-l}(w_{n+1})\|_{L^2} \\
    &\lesssim \sum_{|l|\ge 4|k|} \frac{|k|}{|l|^3} a(|l|)^{n+2} \ell_0(|l|)^\beta \lesssim a(|k|)^{n+2} \ell_0(|k|)^\beta.
\end{align*}
Thus, the same reasoning as in \eqref{e:low-Duhamel} yields that $\Phidiag \in \scrA_{n+2}$.

Finally, we prove $\Phirem = \tilB(v_n-v,w_{n+1}) + \tilB(w_{n+1},v_{n+1}-v) \in \scrA_{n+2}$. We prove it term by term. First consider $\tilB(v_n-v,w_{n+1})$. Taking $f=v_n-v \in \scrA_2$, $g = w_{n+1} \in \scrA_{n+1}$, and $h=\cF_k(f \ringotimes g) - \bE\cF_k(f \ringotimes g)$ as the fluctuation. Then \eqref{e:Fk_B(v,wn+1)} yields that
\[ \cF_k(\tilB(f,g)) = \cL_k(h) + \cL_k(\bE\cF_k(f \ringotimes g)). \]
Then Lemma \ref{lemma:product-est} \eqref{e:product-fluc-Am+n} yields $\cL_k(h) \in \scrA_{n+3} \subset \scrA_{n+2}$. Meanwhile, applying \eqref{e:sum-products} for $p=2$ yields that
\[ |\bE\cF_k(f \ringotimes g)| \le \sum_l \|Y_{l,k}\|_{L^2} \lesssim a(|k|)^{n+2}\ell_0(|k|)^\beta. \]
Thus, we have $\tilB(v_n-v,w_{n+1}) \in \scrA_{n+2}$. For the other term, notice that $v_{n+1}-v=(v_n-v)+w_{n+1} \in \scrA_2$. The same reasoning yields that $\tilB(w_{n+1},v_{n+1}-v) \in \scrA_{n+2}$. Hence, we get $\Phirem \in \scrA_{n+2}$. This proves \ref{item:products}.

\medskip

Let us finish by proving $\Phi(v) \in \scrA_2$ as asserted. Take $f=g=v$. As $\cL_k(D) = -\hatW(\cdot,k)$, we get
\[ \cF_k(\Phi(v)) = \cL_k(h) + \cL_k( \bE\cF_k(v \ringotimes v) - a(|k|)D). \]
Applying Lemma \ref{lemma:product-est} \eqref{e:product-fluc-Am+n} yields $\cL_k(h) \in \scrA_2$. Meanwhile, we invoke Proposition \ref{prop:v} \ref{item:v*v(k)-a(k)D-error} to get $|\bE\cF_k(v \ringotimes v) - a(|k|)D| \lesssim a(|k|)^2$. Therefore, again, the same reasoning as in \eqref{e:low-Duhamel} implies $\Phi(v) \in \scrA_2$. This completes the proof.
\qed

\subsection{Proof of Lemma \ref{lemma:product-est}}
\label{ssec:pf-product-est}
Pick $\beta \ge 0$ so that \eqref{e:An-sup-time} and \eqref{e:An-t-tau-difference} are valid for $\beta/2$ for both $f \in \scrA_m$ and $g \in \scrA_n$. Let us verify the bounds for such $\beta$. 

First, consider \eqref{e:sum-products} and \eqref{e:sum-low}. Note that for $r>0$, $\cF_{l+k}^r(f) \ringotimes \cF_{-l}^r(g)$ depends only on the increments on $[t-r,t]$. Using Jensen's inequality $\|Y^r\|_{L^p} \le \|Y\|_{L^p}$ and H\"older's inequality, we get
\begin{align*}
    \|Y_{l,k} - Y_{l,k}^r\|_{L^p}
    &\le \|Y_{l,k} - \cF_{l+k}^r(f) \ringotimes \cF_{-l}^r(g)\|_{L^p} + \|Y_{l,k}^r - \cF_{l+k}^r(f) \ringotimes \cF_{-l}^r(g)\|_{L^p} \\
    &\lesssim \|\cF_{l+k}(f)-\cF_{l+k}^r(f)\|_{L^{2p}}\|\cF_{-l}(g)\|_{L^{2p}} + \|\cF_{l+k}(f)\|_{L^{2p}}\|\cF_{-l}(g)-\cF_{-l}^r(g)\|_{L^{2p}}.
\end{align*}

Consider the dyadic decomposition. For $N = 2^j |k|$ with $j \in \bZ$, when $N/2 < |l| \wedge |l+k| \le N$, we have $|l| \vee |l+k| \sim N+|k|$. Applying \eqref{e:An-sup-time} and \eqref{e:An-t-tau-difference} for $2p$ yields that
\begin{equation}
    \label{e:product}
    \begin{aligned}
        &\sum_{N/2 < |l| \wedge |l+k| \le N} \left( \|Y_{l,k}\|_{L^p} + (N\sqrt r)^{1/2} \|Y_{l,k} - Y_{l,k}^r\|_{L^p} \right) \\
        &\quad \lesssim \sum_{N/2 < |l| \wedge |l+k| \le N} \frac{a(|l+k|)^m}{|l+k|} \ell_{2p}(|l+k|)^{\beta/2} \frac{a(|l|)^n}{|l|} \ell_{2p}(|l|)^{\beta/2} \left( 1+\frac{N^{1/2}}{|l+k|^{1/2}}+\frac{N^{1/2}}{|l|^{1/2}} \right) \\
        &\quad \lesssim a(N)^{m+n} \ell_p(N)^\beta \sum_{N/2 < |l| \wedge |l+k| \le N} \frac{1}{|l||l+k|} \lesssim \frac{N}{N+|k|} a(N)^{m+n} \ell_p(N)^\beta.
    \end{aligned}
\end{equation}
Here we use the fact that for $s \ge N/2$ and $\gamma \ge 1$, $a(s)^{\gamma} \ell_{2p}(s)^{\beta/2} \lesssim a(N)^{\gamma} \ell_p(N)^{\beta/2}$.

To prove \eqref{e:sum-low}, notice that for $j \le 3$, we have $a(N)\lesssim (1+|j|)a(|k|)$ by \eqref{e:a}. Thus, multiplying \eqref{e:product} by $2^{-j/2} = (|k|/N)^{1/2}$ and then taking summation, we get
\begin{align*}
    &\sum_{|l|\wedge|l+k|\le8|k|}
    \left(\|Y_{l,k}\|_{L^p}+(|k|\sqrt r)^{1/2}\|Y_{l,k}-Y_{l,k}^r\|_{L^p}\right) \\
    &\quad\lesssim a(|k|)^{m+n}\ell_p(|k|)^\beta\sum_{j\le3}2^{j/2}(1+|j|)^{m+n}
    \lesssim a(|k|)^{m+n}\ell_p(|k|)^\beta.
\end{align*}
This proves \eqref{e:sum-low}. 

Meanwhile, \eqref{e:sum-products} follows from \eqref{e:product} and \eqref{e:sum-a} as for $j>3$,
\[ \sum_{|l|\wedge|l+k|>8|k|} \|Y_{l,k}\|_{L^p} \lesssim \int_{|k|}^\infty a(s)^{m+n} \ell_p(s)^\beta \frac{ds}{s} \lesssim a(|k|)^{m+n-1} \ell_p(|k|)^\beta. \]

\medskip 

Next, to prove \eqref{e:product-fluc-Am+n}, we split $\cL_k(h)$ as
\[ \cL_k(h) = \cL_k(h-h^\tau) + \cL_k(h^\tau). \]
We first consider $\cL_k(h-h^\tau)$. Note that $h-h^\tau = \sum_l (Y_{l,k}-Y_{l,k}^\tau)$, and Jensen's inequality yields $\|Y_{l,k}-Y_{l,k}^\tau\|_{L^p} \le 2\|Y_{l,k}\|_{L^p}$. Then a verbatim adaptation of the arguments in \eqref{e:sum-low} for $j \le 0$ and in \eqref{e:product} for $j>0$ yields that
\begin{equation}
    \label{e:sum-product-difference}
    \begin{aligned}
        |k|\|\cL_k(h-h^\tau)(t)\|_{L^p}
        &\lesssim \sup_s \|h(s,k)-h^\tau(s,k)\|_{L^p} \\
        &\lesssim a(|k|)^{m+n} \ell_p(|k|)^\beta
        \sum_{j \ge 0} \frac{1}{1+(2^j|k| \sqrt\tau)^{1/2}} \\
        &\lesssim a(|k|)^{m+n} \ell_p(|k|)^\beta
        \int_{|k|}^\infty \frac{1}{1+(s\sqrt\tau)^{1/2}} \frac{ds}{s} \\
        &= 2a(|k|)^{m+n} \ell_p(|k|)^\beta
        \log\left(1+(|k|\sqrt\tau)^{-1/2}\right).
    \end{aligned}
\end{equation}

To estimate $\cL_k(h^\tau)$, we use the independence of Brownian increments on disjoint intervals of length $\tau$ to gain a factor $p|k|\sqrt\tau$ after integration in time. Indeed, take 
\[ \tau := \frac{a(|k|)^2}{p^2|k|^2} \]
so that $p|k| \sqrt\tau = a(|k|)$. For $0 \le \theta <\tau$ and $j \ge 0$, write $s_j:=t-\theta-j\tau$ and
\[ d_j(\theta) := e^{-4\pi^2|k|^2(\theta+j\tau)+2\pi i k\cdot(X(t)-X(s_j))} h^\tau(s_j,k)k. \]
Splitting \eqref{e:cL} into intervals of length $\tau$, we have
\[ \cL_k(h^\tau)(t) = 2\pi i\bP_k \int_0^\tau \sum_{j \ge 0} d_j(\theta) d\theta. \]
The series converges absolutely in $L^p$ by \eqref{e:sum-products} and the exponential decay. For fixed $\theta$, the phase $e^{2\pi i k\cdot(X(t)-X(s_j))} = e^{2\pi i\sqrt{2} k_1(B_t-B_{s_j})}$ depends only on the increments on $[s_j,t]$. For $i<j$, $d_i(\theta)$ depends only on the increments on $[s_{i+1},t]\subset [s_j,t]$. Since $h^\tau(s_j,k)$ is of mean zero and depends only on the increments on $[s_{j+1},s_j]$, we have
\begin{align*}
    \bE(d_j(\theta) \mid (B_t-B_s)_{s_j \le s \le t})
    &= e^{-4\pi^2 |k|^2 (\theta+j\tau)+2\pi i\sqrt{2} k_1(B_t-B_{s_j})} \bE(h^\tau(s_j,k))k \\
    &= 0.
\end{align*}
Hence, $(d_j(\theta))_{j \ge 0}$ is a martingale difference sequence in $\bC^2$. We invoke Burkholder's square function inequality \cite[Theorem 3.1]{Burkholder1988-sharp} to get
\[ \left\| \sum_j d_j(\theta) \right\|_{L^p}^2 \le (p-1)^2 \left\| \sum_j |d_j(\theta)|^2 \right\|_{L^{p/2}} \le (p-1)^2 \sum_j \|d_j(\theta)\|_{L^p}^2. \]
Applying Cauchy-Schwarz inequality in $\theta$ and writing $s=\theta+j\tau$, we get
\begin{align*}
    |k|^2 \|\cL_k(h^\tau)(t)\|_{L^p}^2
    &\le 4\pi^2 |k|^2 \tau \int_0^\tau \left\| \sum_{j \ge 0} d_j(\theta) \right\|_{L^p}^2 d\theta \\
    &\le 4\pi^2 |k|^4 (p-1)^2 \tau \int_0^\infty e^{-8 \pi^2 |k|^2s} \|h^\tau(t-s,k)\|_{L^p}^2 ds \\
    &\le \frac{1}{2} (p-1)^2 |k|^2 \tau \sup_s \|h^\tau(s,k)\|_{L^p}^2.
\end{align*}
Using Jensen's inequality and \eqref{e:sum-products}, we obtain
\begin{align*}
    |k| \|\cL_k(h^\tau)(t)\|_{L^p}
    &\lesssim p|k| \sqrt{\tau} \sup_s \|h^\tau(s,k)\|_{L^p} \\
    &\lesssim a(|k|)\sup_s \sum_l \|Y_{l,k}(s)\|_{L^p}
    \lesssim a(|k|)^{m+n} \ell_p(|k|)^\beta.
\end{align*}

Combining it with \eqref{e:sum-product-difference} and using $|k| \sqrt\tau = a(|k|)/p$ and \eqref{e:a}, we obtain
\begin{equation}
    \label{e:time-average}
    \begin{aligned}
        |k| \sup_s \|\cL_k(h)(s)\|_{L^p}
        &\lesssim a(|k|)^{m+n} \ell_p(|k|)^\beta
        \left( 1+ \log\left(1+\sqrt{p/a(|k|)}\right) \right) \\
        &\lesssim a(|k|)^{m+n} \ell_p(|k|)^{\beta+1}.
    \end{aligned}
\end{equation}

Now, let us verify the conditions in Definition \ref{def:An} to show $\cL_k(h) \in \scrA_{m+n}$. First, by \eqref{e:cL}, it is clear that $\cL_k(h)$ is divergence free. By \eqref{e:sum-products}, Fubini's theorem yields that $e^{-2\pi i k\cdot X(t)} \cL_k(h)(t)$ is locally absolutely continuous almost surely, so the Fourier coefficients of $\cL_k(h)$ are almost surely continuous.

To prove \eqref{e:An-sup-time}, we split \eqref{e:cL} at $s \le t$ to get
\begin{equation}
    \label{e:cL-split}
    \begin{aligned}
        \cL_k(h)(t)
        &= e^{-4\pi^2 |k|^2(t-s)+2\pi i k\cdot(X(t)-X(s))} \cL_k(h)(s) \\
        &\quad + 2\pi i \bP_k \int_s^t e^{-4\pi^2 |k|^2(t-\theta)+2\pi i k\cdot(X(t)-X(\theta))} h(\theta,k) k d\theta.
    \end{aligned}
\end{equation}
Thus,
\[ \sup_{s \le t \le s+\tau} |\cL_k(h)(t)| \le |\cL_k(h)(s)| + 2\pi |k| \int_s^{s+\tau} |h(\theta,k)| d\theta. \]
By monotonicity of the $L^p$ norms and $\ell_{\lambda+\log|k|}(|k|) \lesssim \ell_p(|k|)$, it suffices to consider $p \ge \lambda+\log|k|$. Thus, we have $(1+\tau^{-1})^{1/p} \lesssim (1+p^4 e^{2p})^{1/p} \lesssim 1$, and $|k|^2 \tau = a(|k|)^2/p^2 \lesssim a(|k|)$. Cover $[t,t+1]$ by intervals of length $\tau$. Taking summation, we get from \eqref{e:time-average} and \eqref{e:sum-products} that
\begin{align*}
    &|k| \left\| \sup_{t \le s \le t+1} |\cL_k(h)(s)| \right\|_{L^p} \\
    &\quad \lesssim (1+\tau^{-1})^{1/p} \left( |k| \sup_s \|\cL_k(h)(s)\|_{L^p} + |k|^2 \tau \sup_s \|h(s,k)\|_{L^p} \right) \\
    &\quad \lesssim a(|k|)^{m+n} \ell_p(|k|)^{\beta+1}.
\end{align*}

Finally, consider \eqref{e:An-t-tau-difference}. Let $r>0$ and $s=t-r/2$. For $s \le \theta \le t$, $e^{2\pi i k\cdot(X(t)-X(\theta))} h^{r/2}(\theta,k)$ depends only on the increments on $[\theta-r/2,t] \subset [t-r,t]$. Thus, conditioning on the increments on $[t-r,t]$ leaves the integral in \eqref{e:cL-split} with $h^{r/2}$ in place of $h$ unchanged. Subtracting this integral and applying Jensen's inequality, \eqref{e:time-average} and \eqref{e:sum-product-difference} with $\tau=r/2$, we get
\begin{align*}
    &|k| \|\cL_k(h)(t)-(\cL_k(h))^r(t)\|_{L^p} \\
    &\quad \lesssim e^{-2\pi^2 |k|^2r} |k| \|\cL_k(h)(s)\|_{L^p} + \sup_{s \le \theta \le t} \|h(\theta,k)-h^{r/2}(\theta,k)\|_{L^p} \\
    &\quad \lesssim a(|k|)^{m+n} \ell_p(|k|)^{\beta+1} \left( e^{-2\pi^2 |k|^2r} + \log\left(1+(|k| \sqrt{r/2})^{-1/2}\right) \right) \\
    &\quad \lesssim a(|k|)^{m+n} \ell_p(|k|)^{\beta+1} (|k| \sqrt{r})^{-1/2}.
\end{align*}
This proves $\cL_k(h) \in \scrA_{m+n}$. The proof is complete.
\qed
\section{Proof of Theorem \ref{thm:stationary}}
\label{sec:stationary}
A recent work of Cheskidov and the author proved the uniqueness of stationary weak solutions in $L^2 \cap B^{-1}_{\infty,1}(\bT^2)$, using the energy flux method, see \cite[Theorem 1.10]{Cheskidov-Hou2026-NS-nonunique-Besov}. The reader can refer to \cite{Triebel1983,Bahouri-Chemin-Danchin2011-book,Sawano2018-book-Besov} for the definition and properties of Besov spaces to be used later. Thus, we only need to show that if $u \in L^2(\bT^2)$ is a stationary weak solution, then it also belongs to $B^{-1}_{\infty,1}(\bT^2)$.

To this end, we exploit the smallness of the bilinear term in high frequency. Let $\chi \in \Cc(\bR^2)$ be a radial bump function, supported in $B(0,1)$, equal to 1 on $B(0,3/4)$. For any dyadic integer $N \ge 1$, define the \emph{Littlewood-Paley projection} $P_{\le N}$ by
\[ \widehat{P_{\le N} f}(k) := \chi(k/N)\hatf(k), \]
and the companions
\[ P_{>N} := \id-P_{\le N}, \quad P_1 := P_{\le 1}, \quad P_N := P_{\le N} - P_{\le N/2} ~ (N \ge 2). \]
Define
\[ b_N := \sup_{M \ge N} M^{-2} \|P_M(u \ringotimes u)\|_\infty. \]
Bernstein's inequality yields that
\[ b_N \lesssim \sup_{M \ge N} \|P_M(u \ringotimes u)\|_1 \lesssim \|u \ringotimes u\|_1 \lesssim \|u\|_2^2. \]
\begin{prop}[Smallness at high frequencies]
    \label{prop:stationary-tail}
    Let $u \in L^2(\bT^2)$ be a stationary weak solution to \eqref{e:NS}. For any dyadic integers $N \ge 8$ and $1 \le N'\le N/4$,
    \[ N^{-1} \|P_N u\|_\infty \lesssim b_N \lesssim b_{N/8} \left( \frac{N'}{N} \|u\|_2 + (1+\|u\|_2) \|P_{>N'} u\|_2 \right). \]
\end{prop}

\begin{proof}[Proof of Theorem \ref{thm:stationary} admitting Proposition \ref{prop:stationary-tail}]
Let $u \in L^2(\bT^2)$ be a stationary weak solution to \eqref{e:NS}. Let $N,N' \ge 8$ be dyadic integers with $N' \le N^{1/2} <2N'$. Thus, we have $N'/N \le N^{-1/2}$ and Plancherel's identity yields that $\|P_{>N'} u\|_2$ tends to $0$ as $N \to \infty$. Thus Proposition \ref{prop:stationary-tail} implies that there exists $N_0 \ge 8$ such that
\[ b_N \le \frac{1}{2} b_{N/8}, \quad N \ge N_0. \]
In particular, we infer that for any $M \ge N_0$,
\[ \sum_{N \le M} b_N \le \sum_{N<N_0} b_N + \frac{1}{2} \sum_{N_0 \le N \le M} b_{N/8} \le \sum_{N<N_0} b_N + \frac{1}{2} \sum_{N \le M} b_N. \]
Using Proposition \ref{prop:stationary-tail} again, we get
\[ \sum_N N^{-1}\|P_N u\|_\infty \lesssim \|u\|_2 + \sum_N b_N \le \|u\|_2 + 2 \sum_{N<N_0} b_N < \infty. \]
Therefore, we obtain $u \in B^{-1}_{\infty,1}(\bT^2)$, and \cite[Theorem 1.10]{Cheskidov-Hou2026-NS-nonunique-Besov} implies $u=0$. This completes the proof.
\end{proof}

\subsection{Proof of Proposition \ref{prop:stationary-tail}}
\label{ssec:pf-prop-stationary-tail}
For simplicity, we introduce a complex representation of $u$ in the 2D case. This idea comes from \cite{Choffrut-Szekelyhidi2014}. Write $w := u_1+iu_2$. Then we have
\[ u \ringotimes u = \frac{1}{2} \begin{pmatrix}
  u_1^2-u_2^2 & 2u_1u_2 \\
  2u_1u_2 & u_2^2-u_1^2
\end{pmatrix}
=\frac{1}{2} \begin{pmatrix}
  \Re(w^2) & \Im(w^2) \\ 
  \Im(w^2) & -\Re(w^2)
\end{pmatrix}. \]
As $P_N \ovw = \overline{P_N w}$, we get $|P_N w|=|P_N u|$ and $|P_N(w^2)| \sim |P_N(u\ringotimes u)|$. The same also applies to $P_{\le N}$ and $P_{>N}$. 

To prove the first inequality, we take the Fourier transform on both sides of \eqref{e:NS} and test against $k^\perp := (-k_2,k_1)$ to get
\[ 2\pi |k|^2 k^\perp \cdot \hatu(k) = -i(k^\perp)^T \widehat{u \ringotimes u}(k) k = -i(-2k_1k_2, k_1^2-k_2^2) \widehat{u \ringotimes u}(k) \bfe_1. \]
Then we infer that
\begin{equation}
    \label{e:stationary-symbol}
    \hatw(k) = \frac{i(k_1+ik_2)}{|k|^2} k^\perp \cdot \hatu(k) = \psi(k) \widehat{u\ringotimes u}(k) \bfe_1,
\end{equation}
where the multiplier $\psi$ is given by
\[ \psi(k) := \frac{k_1+ik_2}{2\pi|k|^4}(-2k_1k_2,k_1^2-k_2^2). \]
Note that $\psi$ is of order $|k|^{-1}$, so the first inequality in Proposition \ref{prop:stationary-tail} follows from the classical Littlewood-Paley theory as
\[ N^{-1} \|P_N w\|_\infty \lesssim N^{-2} \|P_N(u \ringotimes u)\|_\infty \le b_N. \]

Next, to the second inequality, we consider a second high-frequency cut-off
\[ |P_N (u \ringotimes u)| \sim |P_N(w^2)| \le |P_N((P_{\le 8N} w)^2)| + |P_N(w^2 - (P_{\le 8N} w)^2)|. \]
The high-frequency error follows from the following
\begin{lemma}
    \label{lem:stationary-high}
    For $N \ge 8$,
    \[ N^{-2} \|P_N(w^2 - (P_{\le 8N} w)^2)\|_\infty \lesssim b_N \|P_{>N}(u \ringotimes u)\|_1. \]
\end{lemma}
The proof of Lemma \ref{lem:stationary-high} is deferred to Section \ref{ssec:stationary-Stokes}. Admitting this lemma, we observe that for $N' \le N/4$,
\begin{align*}
    \|P_{>N}(u \ringotimes u)\|_1 
    &\sim \|P_{>N}(w^2)\|_1 = \|P_{>N}(w^2 - (P_{\le N'} w)^2)\|_1 \\
    &= \left\|P_{>N} \left( (P_{>N'} w)(w + P_{\le N'}w) \right) \right\|_1 \lesssim \|P_{>N'} u\|_2 \|u\|_2.
\end{align*}
Gathering the above estimates yields that
\begin{equation}
    \label{e:stationary-high-error}
    N^{-2} \|P_N(w^2 - (P_{\le 8N} w)^2)\|_\infty \lesssim b_N \|P_{>N'} u\|_2 \|u\|_2.
\end{equation}

For the low frequency part, observe that
\begin{align*}
    P_N((P_{\le 8N} w)^2) 
    &= P_N((P_{\le 8N} w)^2 - (P_{\le N/8} w)^2) \\
    &= P_N \left( (P_{\le 8N} w + P_{\le N/8} P_{\le 8N} w)(P_{\le 8N} w -P_{\le N/8} w) \right).
\end{align*}
Thus, Bernstein's inequality yields that
\begin{align*}
    N^{-2} \|P_N((P_{\le 8N} w)^2)\|_\infty 
    &\lesssim N^{-2} \|P_{\le 8N} w\|_\infty \sum_{N/8 < M \le 8N}\|P_M w\|_\infty \\
    &\lesssim N^{-1} b_{N/8} \|P_{\le 8N} w\|_\infty \\
    &\lesssim b_{N/8} (N^{-1} \|P_{\le N'} w\|_\infty + \|P_{>N'} w\|_2) \\
    &\lesssim b_{N/8} (N' N^{-1} \|u\|_2 + \|P_{>N'} u\|_2).
\end{align*}
Observe that the implicit constant does not depend on $N$. Thus, as $b_N \le b_{N/8}$ and $b_{M/8} \le b_{N/8}$ for $M \ge N$, gathering the above estimates with \eqref{e:stationary-high-error} yields that
\[ b_N \lesssim b_{N/8} \left( \frac{N'}{N} \|u\|_2 + (1+\|u\|_2) \|P_{>N'} u\|_2 \right), \]
as desired. This completes the proof.
\qed

\subsection{Proof of Lemma \ref{lem:stationary-high}}
\label{ssec:stationary-Stokes}
The proof is based on a bilinear representation of the high-frequency error $P_N(w^2 - (P_{\le 8N} w)^2)$ by $P_{>N}(u \ringotimes u)$ and a novel bilinear estimate.

\begin{proof}[Proof of Lemma \ref{lem:stationary-high}]
    Let $L>8N$ be a dyadic integer. Note that
    \begin{align*}
        P_N((P_{\le L} w)^2-(P_{\le 8N} w)^2)
        &= \sum_{8N<M\le L} P_N((P_M w)(P_{\le M} w + P_{\le M/2} w)) \\
        &= \sum_{8N<M\le L} P_N((P_M w)(P_M w + 2P_{M/2} w)).
    \end{align*} 
    Define
    \[ \hatPsi_M(k) := (\chi(k/M) - \chi(2k/M)) \psi(k). \]
    Using \eqref{e:stationary-symbol} and $P_M P_{>N}=P_M$ for $M\ge 8N$, we have
    \begin{equation}
        \label{e:PMw}
        P_M w = \Psi_M * (P_{>N}(u \ringotimes u) \bfe_1).
    \end{equation}

    Moreover, define
    \[ \hatvarphi_N(k) := N^{-2}(\chi(k/N)-\chi(2k/N)). \]
    Since $N^{-2}P_N f=\varphi_N*f$ and $u \ringotimes u$ is symmetric, using \eqref{e:PMw}, we obtain
    \begin{equation}
        \label{e:stationary-kernel-pairing}
        \begin{aligned}
            & N^{-2} P_N((P_{\le L} w)^2-(P_{\le 8N} w)^2)(x) \\
            &\quad = \sum_{8N<M\le L} \int_{\bT^2} \varphi_N(x-t) (P_M w)(t) (P_M w+2P_{M/2} w)(t) dt \\
            &\quad = \iint_{\bT^2 \times \bT^2} \left( P_{>N}(u \ringotimes u)(y) K(y,z) P_{>N}(u \ringotimes u)(z) \right)_{11} dydz,
        \end{aligned}
    \end{equation}
    where the bilinear kernel $K(y,z)$ is given by
    \begin{align*}
        K(y,z) 
        &:= \sum_{8N < M \le L} \int_{\bT^2} \varphi_N(x-t) \Psi_M(t-y)^T (\Psi_M + 2\Psi_{M/2})(t-z) dt \\
        &=: \sum_{8N<M \le L} K_M(y,z).
    \end{align*}
    
    The following lemma presents a pointwise bound for $K(y,z)$.
    \begin{lemma}
        \label{lemma:K-kernel-bound}
        The kernel $K(y,z)$ satisfies the following pointwise kernel bound
        \begin{equation}
            \label{e:stationary-kernel}
            |\nabla^j K(y,z)| \lesssim |y-z|^{-j}, \quad y \ne z, \quad j \ge 0,
        \end{equation}
        where the implicit controlling constant is independent of $x$, $N$, and $L$.
    \end{lemma}

    The proof is deferred to Section \ref{ssec:pf-K-kernel-bound}. Admitting Lemma \ref{lemma:K-kernel-bound}, thanks to \eqref{e:stationary-kernel}, we apply Proposition \ref{prop:stationary-bilinear} to \eqref{e:stationary-kernel-pairing} to get
    \begin{align*}
        N^{-2} \|P_N((P_{\le L} w)^2 - (P_{\le 8N} w)^2)\|_\infty
        &\lesssim \|P_{>N}(u \ringotimes u)\|_{B^{-2}_{\infty,\infty}} \|P_{>N}(u \ringotimes u)\|_1 \\
        &\lesssim \sup_{M\ge N} M^{-2} \|P_M(u \ringotimes u)\|_\infty \|P_{>N}(u \ringotimes u)\|_1 \\
        &= b_N \|P_{>N}(u \ringotimes u)\|_1.
    \end{align*}
    Moreover, note that
    \[ N^{-2} \|P_N((P_{\le L} w)^2-w^2)\|_\infty \le \|\varphi_N\|_\infty \|P_{>L} w\|_2 \|P_{\le L} w + w\|_2, \]
    which tends to 0 as $L \to \infty$. Note that the implicit constant does not depend on $L$, so we obtain
    \[ N^{-2} \|P_N(w^2 - (P_{\le 8N} w)^2)\|_\infty \lesssim b_N \|P_{>N}(u \ringotimes u)\|_1 \]
    as desired. This completes the proof.
\end{proof}

Therefore, it boils down to the proofs of Lemma \ref{lemma:K-kernel-bound} and Proposition \ref{prop:stationary-bilinear}.

\subsection{Proof of Lemma \ref{lemma:K-kernel-bound}}
\label{ssec:pf-K-kernel-bound}
We first derive a cheap kernel bound by straightforward estimates as 
\begin{equation}
    \label{e:KM-cheap-bound}
    |\nabla^j K_M(y,z)| \lesssim \frac{M^j}{(1+M|y-z|)^{j+4}}.
\end{equation}
Indeed, let $\Psi \in \scrS(\bR^2)$ be a Schwartz function given by $\hatPsi(\xi):=(\chi(\xi)-\chi(2\xi)) \psi(\xi)$. Then we have $\hatPsi_M(k) = M^{-1} \hatPsi(k/M)$. Poisson's summation formula yields that
\[ \Psi_M(t) = M^{-1} \sum_{k \in \bZ^2} \hatPsi(k/M) e^{2\pi ik \cdot t} = M \sum_{l \in \bZ^2} \Psi(M(t+l)). \]
Taking derivatives on both sides and using the Schwartz property of $\Psi$, we get that for any $0 \le r \le j$,
\begin{equation}
    \label{e:PsiM-cheap}
    |\nabla^r \Psi_M(t)| \lesssim M^{1+r} \sum_{l \in \bZ^2} (1+M|t+l|)^{-j-4} \lesssim \frac{M^{1+r}}{(1+M|t|)^{j+4}}.
\end{equation}
The same also holds for $\Psi_{M/2}$. Using inverse Fourier transform, we also get
\begin{equation}
    \label{e:varphiN-Linfty-cheap}
    \|\varphi_N\|_\infty + N^{-1} \|\nabla \varphi_N\|_\infty \lesssim 1.
\end{equation}
Thus, \eqref{e:PsiM-cheap} follows from direct computation and $1+M|y-z| \le (1+M|t-y|)(1+M|t-z|)$.

However, the cheap bound \eqref{e:PsiM-cheap} is not enough. Indeed, for $j=0$ and $M|y-z| \le 1$, \eqref{e:PsiM-cheap} only yields $|K_M(y,z)| \lesssim 1$, which is not summable in $M$. To get additional decay in $M$, we employ the cancellation argument of Bourgain and Brezis \cite[\S 4]{Bourgain-Brezis2003-div-eq} to exploit the rotational symmetry of $\Psi_M$. Observe that under the rotation $k \mapsto k^\perp := (-k_2,k_1)$, one has $\psi(k^\perp) = -i\psi(k)$, and
\[ \Psi_M(-t_2,t_1) = \sum_{k \in \bZ^2} \hatPsi_M(k^\perp) e^{2\pi i k\cdot t} = -i\Psi_M(t_1,t_2). \]
Using the change of variables $(t_1,t_2) \mapsto (-t_2,t_1)$, we infer that
\begin{equation}
    \label{e:KM-cancellation}
    \int_{\bT^2} \Psi_M^T (\Psi_M + 2\Psi_{M/2}) dt = (-i)^2 \int_{\bT^2} \Psi_M^T (\Psi_M + 2\Psi_{M/2}) dt = 0.
\end{equation}

Now, we estimate the diagonal term $K_M(y,y)$. Using the cheap bound \eqref{e:PsiM-cheap} and the cancellation \eqref{e:KM-cancellation}, we subtract $\varphi_N(x-y)$ in the integral of $K_M$ to get
\begin{align*}
    |K_M(y,y)| &\lesssim M^2 \int_{\bT^2} \frac{|\varphi_N(x-t)-\varphi_N(x-y)|}{(1+M|t-y|)^8} dt \\
    &\lesssim \frac{N}{M} \int_{\bR^2} \frac{|t|}{(1+|t|)^8} dt \lesssim \frac{N}{M}.
\end{align*}
The mean value theorem and the cheap bound \eqref{e:KM-cheap-bound} with $j=1$ yield that
\[ |K_M(y,z)| \le |K_M(y,y)| + |y-z| \|\nabla_z K_M\|_\infty \lesssim \frac{N}{M} + M|y-z|. \]
For $j\ge 1$ and $M|y-z|\le 1$, we have $(M|y-z|)^j \le M|y-z|$. Thus, using \eqref{e:KM-cheap-bound} again, we infer that for any $j\ge 0$ and $y\ne z$,
\begin{align*}
    |y-z|^j |\nabla^j K(y,z)|
    &\le \sum_{8N<M\le L} |y-z|^j |\nabla^j K_M(y,z)| \\
    &\lesssim \sum_{M>8N} \frac{N}{M} + \sum_{M|y-z|\le 1} M|y-z| + \sum_{M|y-z|>1} \frac{1}{(M|y-z|)^4} \lesssim 1.
\end{align*}
This proves \eqref{e:stationary-kernel} and completes the proof.
\qed

\subsection{Proof of Proposition \ref{prop:stationary-bilinear}}
\label{ssec:pf-stationary-bilinear}
By homogeneity, we may assume that $\|f\|_{B^{-d}_{\infty,\infty}} = \|g\|_{B^{-d}_{\infty,\infty}} = 1$. Define the measure
\[ d\mu := (|f(x)|+|g(x)|)dx, \]
Then it suffices to prove
\begin{equation}
    \label{e:bilinear-reduced}
    \left| \iint_{\bT^d \times \bT^d} f(y)K(y,z)g(z) dydz \right| \lesssim \mu(\bT^d) = \|f\|_1+\|g\|_1.
\end{equation}
The proof is based on a telescoping argument. We first establish a local estimate, then decompose the kernel $K$ with respect to the distance to the diagonal, and expand it over scales via telescoping.

\subsubsection{Local estimates}
\label{sssec:pf-bilinear-local}
Let $x \in \bT^d$ and $0<h \le 1$. Write $Q_h(x):=x+(-h/2,h/2)^d$. Let $E \subset \bT^d$ be a measurable subset with $|E|\lesssim h^d$ and $\eta \in C^\infty(\bT^d)$ be a test function with $\supp\eta \subset E$. We claim that
\begin{equation}
    \label{e:stationary-Besov-test}
    |\langle f,\eta \rangle| + |\langle g,\eta \rangle| \lesssim \omega(\mu(E)) \max_{0\le j\le 2d} h^j \|\nabla^j\eta\|_\infty,
\end{equation}
where
\[ \omega(s) := \frac{s}{1+s} \sim \min\{1,s\}, \quad s \ge 0. \]

Let us verify the claim \eqref{e:stationary-Besov-test}. Indeed, again, by homogeneity, we may assume that $\max_{0\le j\le 2d} h^j\|\nabla^j\eta\|_\infty=1$. Thus, we have
\[ \|\eta\|_1 + h^{2d}\|\Delta^d \eta\|_1 \lesssim |E| \lesssim h^d. \]
As $\|P_M f\|_\infty \le M^d \|f\|_{B^{-d}_{\infty,\infty}} = M^d$, we split the sum at $Mh>1$ and take integration by parts for $Mh>1$ to get
\begin{align*}
    |\langle f,\eta\rangle|
    &\le \sum_{Mh\le 1}\|P_M f\|_\infty\|\eta\|_1
      +\sum_{Mh>1}\|(-\Delta)^{-d}P_M f\|_\infty\|\Delta^d\eta\|_1 \\
    &\lesssim \sum_{Mh\le 1}(Mh)^d+\sum_{Mh>1}(Mh)^{-d}\lesssim 1.
\end{align*}
In the second inequality, we also use $\|(-\Delta)^{-d} P_M f\|_\infty \lesssim M^{-2d} \|P_M f\|_\infty$ for $M \ge 2$, thanks to the classical Littlewood-Paley theory. The same also holds for $g$. Thus, since $\|\eta\|_\infty \le 1$ and $\supp\eta \subset E$, H\"older's inequality yields that
\[ |\langle f,\eta \rangle| + |\langle g,\eta \rangle| \lesssim \min\{1,\mu(E)\} \sim \omega(\mu(E)). \]
This verifies the claim \eqref{e:stationary-Besov-test}.

\subsubsection{Localization}
\label{sssec:pf-bilinear-localization}
We decompose the kernel $K$ with respect to the distance $|y-z|$. Let $\rho \in \Cc(\bR^d)$ be a bump function with $0 \le \rho \le 1$, supported on $(-1,1)^d$ and $\rho=1$ on $[-3/4,3/4]^d$. For $y \in \bT^d \simeq [-1/2,1/2)^d$ and $0< h \le 1$, define $\rho_h(y):=\rho(y/h)$ and
\[ K_h(y,z) := K(y,z)(\rho_{3h}-\rho_h)(z-y). \]
Since $\rho_1 = 1$ on $\bT^d$, we have that for $y \ne z$,
\[ \sum_{j=1}^J K_{3^{-j}}(y,z) = K(y,z)(1-\rho_{3^{-J}}(z-y)) \to K(y,z) \quad \text{ as } J \to \infty. \]
Thus, Lebesgue's dominated convergence theorem yields that the estimates \eqref{e:bilinear-reduced} can be reduced to the following summation across discrete scales
\begin{equation}
    \label{e:bilinear-reduced-3^-j}
    \sum_{h=1/3,1/9,\dots} \left|\iint f(y)K_h(y,z)g(z) dydz \right| \lesssim \mu(\bT^d).
\end{equation}

We first consider the case $h=1/3$. Since $K_{1/3}$ vanishes near the diagonal $\{y=z\}$, we infer that $\max_{0\le j\le 2d} \|\nabla_y^j K_{1/3}\|_\infty \lesssim 1$.
Thus, applying \eqref{e:stationary-Besov-test} with
$E=\bT^d$ and $h=1$, we obtain that
\[ \left| \iint f(y) K_{1/3}(y,z) g(z) dydz \right| \le \int |g(z)| |\langle f,K_{1/3}(\cdot,z) \rangle| dz \lesssim \|g\|_1. \]

Next, consider $h=1/9,1/27,\dots$. Let us localize the integral in $y$. Indeed, observe that on the support of $\rho_{h/4}(y-x) K_h(y,z)$, we have $|y-x|_\infty < h/4$, $3h/4 \le |z-y|_\infty < 3h$, and $h/2 < |z-x|_\infty < 9h/2$. In particular, we get $y \in Q_h(x)$ and $z \in Q_{9h}(x)\setminus Q_h(x)$. Moreover, since $|y-z|\sim h$, the pointwise kernel bound and Leibniz's rule yield that
\[ \max_{|\alpha|,|\beta|\le 2d} h^{|\alpha|+|\beta|} \left\|\partial_y^\alpha \partial_z^\beta \left( \rho_{h/4}(y-x) K_h(y,z) \right) \right\|_\infty \lesssim 1. \]
Thus, applying \eqref{e:stationary-Besov-test} in $y$ with $E=Q_h(x)$, we obtain
\[ \max_{|\beta|\le 2d} h^{|\beta|} \left\| \partial_z^\beta \int \rho_{h/4}(y-x) f(y) K_h(y,z) dy \right\|_\infty \lesssim \omega(\mu(Q_h(x))). \]
Applying \eqref{e:stationary-Besov-test} again in $z$ with $E=Q_{9h}(x)\setminus Q_h(x)$, we conclude that
\begin{equation}
    \label{e:bilinear-localization}
    \begin{aligned}
        \left| \iint f(y) K_h(y,z) g(z) dydz \right|
        &\lesssim \frac{1}{h^d}\int_{\bT^d}
        \left| \iint \rho_{h/4}(y-x) f(y) K_h(y,z) g(z) dydz \right| dx \\
        &\lesssim \frac{1}{h^d} \int_{\bT^d}
        \omega(\mu(Q_h(x))) \omega(\mu(Q_{9h}(x) \setminus Q_h(x))) dx.
    \end{aligned}
\end{equation}

\subsubsection{Telescoping}
\label{sssec:pf-bilinear-telescope}
To sum \eqref{e:bilinear-localization} over $h=1/9,1/27,\dots$, we adapt the telescoping argument of Stolyarov \cite[\S4]{Stolyarov2024-MazyaPhi}. For $0<h\le 1$, define
\[ I(h) := \frac{1}{h^d}\int_{\bT^d} \omega(\mu(Q_h(x))) dx \le \frac{1}{h^d}\int_{\bT^d} \mu(Q_h(x)) dx = \mu(\bT^d). \]
We show that
\begin{equation}
    \label{e:telescope-goal}
    \frac{1}{h^d} \int_{\bT^d} \omega(\mu(Q_h(x))) \omega(\mu(Q_{9h}(x) \setminus Q_h(x))) dx \lesssim I(h)-I(9h).
\end{equation}
Suppose it holds. Then \eqref{e:bilinear-reduced-3^-j} directly follows as
\[ \sum_{h=1/9,1/27,\dots} \left|\iint f(y) K_h(y,z) g(z) dydz \right| \lesssim \sum_{j=2}^\infty \left(I(3^{-j})-I(3^{2-j})\right) \lesssim \mu(\bT^d). \]

Let us verify \eqref{e:telescope-goal}. Indeed, the choice of $\omega$ ensures that for any $s,t\ge 0$,
\[ \omega(s)+\omega(t)-\omega(s+t)
    = \omega(s)\omega(t)\left(1+\frac{1}{1+s+t}\right)
    \ge \omega(s)\omega(t). \]
In particular, $\omega$ is subadditive. Note that up to boundaries,
\[ Q_{9h}(x)\setminus Q_h(x) = \bigcup_{\substack{\nu\in\{-4,\dots,4\}^d\\ \nu\ne 0}} Q_h(x+h\nu). \]
So by subadditivity and translation invariance, we have
\begin{align*}
    \frac{1}{h^d} \int_{\bT^d} \omega(\mu(Q_{9h}(x) \setminus Q_h(x))) dx
    &\le \sum_{\substack{\nu\in\{-4,\dots,4\}^d\\ \nu\ne 0}} \frac{1}{h^d} \int_{\bT^d} \omega(\mu(Q_h(x+h\nu))) dx \\
    &= (9^d-1)I(h).
\end{align*}
Thus, taking $s=\mu(Q_h(x))$ and $t=\mu(Q_{9h}(x)\setminus Q_h(x))$ so that $s+t=\mu(Q_{9h}(x))$, we obtain \eqref{e:telescope-goal} as
\begin{align*}
    \frac{1}{h^d} \int_{\bT^d} \omega(\mu(Q_h(x))) \omega(\mu(Q_{9h}(x)\setminus Q_h(x))) dx 
    &\le I(h)+(9^d-1)I(h)-9^d I(9h) \\
    &\lesssim I(h)-I(9h).
\end{align*}
This completes the proof.
\qed

\bibliographystyle{alpha}
\bibliography{sample}
\end{document}